\documentclass[11pt]{amsart}
\usepackage{amssymb}
\usepackage{amscd}
\usepackage{amsmath}
\usepackage{comment}
\usepackage{color}
\usepackage[dvipsnames]{xcolor}
\usepackage{url}
\usepackage{hyperref}

\newtheorem{theorem}{Theorem}[section]
\newtheorem{cor}[theorem]{Corollary}
\newtheorem{lemma}[theorem]{Lemma}
\newtheorem{prop}[theorem]{Proposition}

\newtheorem*{theorem*}{Theorem (Foia\c{s}, Hamid, Onica and Pearcy, \cite{foias})}

\newtheorem*{theorem**}{Theorem}

\newenvironment{demode}
  {\noindent {{\it Proof of }}}%
  {\par \hfill \fbox{}}

\theoremstyle{definition}

\theoremstyle{definition}
\newtheorem{example}[theorem]{Example}

\newtheorem{rem}[theorem]{Remark}

\newcommand{\N}{\mathbb{N}}

\newcommand{\ran}{\textnormal{ran}}
\newcommand{\Ker}{\textnormal{Ker}\,}

\newcommand{\x}{\textnormal{\textbf{x}}}
\newcommand{\B}{\mathcal{B}}
\newcommand{\HH}{\mathcal{H}}

\newcommand{\Rpart}{\textnormal{Re}\,}
\newcommand{\Impart}{\textnormal{Im}\,}

\newcommand{\Span}{ {\textnormal{span}}  }

\begin{document}
	\title[Operators with compact imaginary part]{OPERATORS WITH COMPACT IMAGINARY PART: A STEP FURTHER}
	\author{Norberto Clemente}

\author{Eva A. Gallardo-Gutiérrez}
	\address{Norberto Clemente  and Eva A. Gallardo-Gutiérrez  \newline
		Departamento de Análisis Matemático y Matemática Aplicada,\newline
		Facultad de CC. Matemáticas,
		\newline Universidad Complutense de
		Madrid, \newline
		Plaza de Ciencias N$^{\underbar{\Tiny o}}$ 3, 28040 Madrid,  Spain
		\newline
		and Instituto de Ciencias Matemáticas ICMAT (CSIC-UAM-UC3M-UCM),
		\newline Madrid,  Spain }
\email{norberto.clemente@icmat.es}
	
\email{eva.gallardo@mat.ucm.es}

	\thanks{Both authors are partially supported by Plan Nacional  I+D grant no.  PID2022-137294NB-I00, Spain,
		the Spanish Ministry of Science and Innovation, through the ``Severo Ochoa Programme for Centres of Excellence in R\&D'' (CEX2019-000904-S \&
CEX2023-001347) and from the Spanish
National Research Council, through the ``Ayuda extraordinaria a Centros de Excelencia Severo Ochoa'' (20205CEX001). \newline
First author also acknowledges support of the  Grant PRE2022-101849 funded by MICIU/AEI/10.13039/501100011033 and FSE+}



\date{January, 2026}

\begin{abstract}
By studying the properties of the self-adjoint operators obtained through the \emph{Aronszajn and Smith invariant subspace procedure} for quasitriangular operators, non-trivial closed invariant subspaces for linear bounded operators $T$ on infinite dimensional, separable, complex  Hilbert spaces $\mathcal{H}$ with compact imaginary part $\Impart \, T$ are studied in the spirit of \cite{foias} answering, in particular, a question posed by Foia\c{s}, Hamid, Onica and Pearcy regarding the assumption of $\Impart \, T$ being positive. Moreover, by exhibiting a class of bounded operators with non-zero compact imaginary part, we will show that their approach fails to produce
invariant subspaces in a broader setting, establishing, somehow, a threshold regarding its application. Likewise,  given a linear bounded operator $T$, we introduce the subclass $\mathcal{S}_T\subset \mathcal{B}(\mathcal{H})$ of the linear bounded operators acting on $\mathcal{H}$
$$
\mathcal{S}_T=\{Q\in\mathcal{B}(\mathcal{H}):\, (I-Q)TQ \text{ is self-adjoint} \},
$$
and show that every non-scalar operator with $\Impart T\geq 0$ (not necessarily compact) such that there exists a self-adjoint $Q\in \mathcal{S}_T$ with eigenvalues in  $(0,1)$ always has non-trivial closed \emph{hyperinvariant subspaces}, which extends Foia\c{s}, Hamid, Onica and Pearcy's Theorem to a larger class of operators.
Further properties of the operators belonging to $\mathcal{S}_T$ are studied, presenting a new proof of Lomonosov Theorem on the existence of non-trivial \emph{real invariant subspaces} for compact perturbations of self-adjoint operators and proving, in the general scenario, that every linear bounded operator acting on a separable, infinite dimensional, complex Hilbert space $\mathcal{H}$ has a non-trivial closed invariant subspace if and only if for each linear bounded operator $T$ there exists a self-adjoint operator $Q\in \mathcal{S}_T$, other than the zero and the identity operators.
\end{abstract}

\maketitle

\section{Introduction}

The interest in the structure of non-self-adjoint operators on infinite dimensional complex Hilbert spaces has motivated, for decades, the study of invariant subspaces of operators. The classical theory of the characteristic operator function, initiated by Livsic \cite{Livsic}; the study of triangular models by Brodskii and co-workers \cite{Br1, Br2} or the unitary dilation theory of Sz.-Nagy and Foia\c{s} \cite{Sz-F} (see also \cite{Sz-F2}) constitute examples of independent interest of any particular structure theory.

\smallskip

Nevertheless, among the simplest non self-adjoint operators, we find linear bounded operators $T$ with compact imaginary part, that is, $\Impart \, T=(T-T^*)/2i$ compact, and, surprisingly, the question whether such operators, or equivalently compact perturbations of self-adjoint operators, have nontrivial closed invariant subspaces has been around for more than sixty years and remains open.  The most significant results in the area trace back to the aforementioned by Livsic \cite{Livsic}, Macaev \cite{macaev}, Schwartz \cite{schwartz}, Gohberg-Krein \cite{Go-Ke2} or Deckard, Douglas and Pearcy \cite{Deckard}, where the authors stated explicitly the problem (see Section 5, Problem 1), providing a significant reduction and highlighting the difficulties with a remarkable example.

\smallskip

More recently, Foia\c{s}, Hamid, Onica and Pearcy \cite{foias} addressed some progress on this \emph{old outstanding problem} (according to them) by  considering the main result in \cite{foias2} which characterizes the set of all (positive semidefinite) $Q$ arising from the Aronszajn-Smith ``invariant subspace procedure" for quasitriangular operators. Recall that a linear bounded operator $T$  in a separable infinite dimensional complex Hilbert space $\mathcal{H}$  is said to be \emph{quasitriangular} if there exists an increasing sequence $\{P_n\}_{n\in \mathbb{N}}$ of finite rank projections converging to the identity $I$ strongly as $n\to \infty$ such that
\begin{equation}\label{eq pn}
\|TP_n -P_n TP_n \|\to 0,  \quad \mbox{ as } n\to \infty.
\end{equation}
Based on Aronszajn and Smith's Theorem \cite{AS}, Halmos \cite{Halmos} introduced the concept of quasitriangular operators in the sixties to prove the existence of invariant subspaces. It is evident that if $T$ is a triangular operator in $\mathcal{H}$, that is to say a linear bounded operator which can be represented as an upper triangular matrix with respect to a suitable orthonormal basis, there exists an increasing sequence of finite rank projections $\{P_n\}_{n\in \mathbb{N}}$ which converge to $I$ strongly as $n\to \infty$ such that for all $n=0, 1, 2, \dots$, we have $TP_n-P_nTP_n=(I-P_n)TP_n=0$. Therefore, the definition of quasitriangularity says, roughly speaking, that $T$ has a sequence of ``approximately invariant'' finite-dimensional subspaces. Compact operators, operators with finite spectrum, decomposable operators or compact perturbations of normal operators are examples of quasitriangular operators. Nonetheless, the (unilateral) shift operator of index one is not quasitriangular; and relevant results due to Douglas and Pearcy \cite{Douglas-Pearcy} and Apostol, Foia\c{s} and Voiculescu \cite{AFV-1} yield that the \emph{Invariant Subspace Problem} is reduced to be proved for quasitriangular operators (see Herrero's book \cite{Herrero} for more on the subject).\smallskip

\smallskip

Given a quasitriangular operator $T$, of particular interest is replacing the sequence $\{P_n\}_{n\in \mathbb{N}}$ of finite rank projections converging strongly to $I$ by a sequence of finite rank projections $\{Q_n\}_{n\in \mathbb{N}}$  converging weakly to an operator $Q$ (other than the zero or the identity operator), with $0\leq Q\leq I$, satisfying also the analogous equation \eqref{eq pn}, namely,
\begin{equation}\label{eq qn}
\|TQ_n -Q_n TQ_n \|\to 0,  \quad \mbox{ as } n\to \infty.
\end{equation}
Indeed, the \emph{Aronszajn-Smith invariant subspace procedure} states that for any quasitriangular operator and any sequence of finite-rank orthogonal projections $\{P_n\}_{n\in \mathbb{N}}$ converging to the identity in the strong operator topology and such that $\|(I-P_n)TP_n\|\rightarrow 0$ as $n\to \infty$, there exist a subsequence $\{P_{n_k}\}_{k\in \mathbb{N}}$ of $\{P_n\}_{n\in \mathbb{N}}$ and a sequence of finite-rank projections $\{Q_{n_k}\}_{k\in \mathbb{N}}$ satisfying
\begin{itemize}
\item $Q_{n_k}\leq P_{n_k}$ for every $k\in\mathbb{N}$,
\item $Q_{n_k}$ converges  to a self-adjoint operator $Q$ in the weak operator topology,
\item $0\lneq Q \lneq I$,
\item $\|(I-Q_{n_k})TQ_{n_k}\|\longrightarrow 0$ as $k\to\infty$,
\end{itemize}
(see \cite[Lemma 5.2]{radjavi}, for instance). In this framework, the advantage is clear: if $Q$ is not a \emph{quasiaffinity}, that is, either $\Ker Q\neq 0$ or $\Ker (I-Q)\neq 0$,  the operator $T$ has non-trivial closed invariant subspaces. Equivalently, if $\sigma_p(Q)$, the point spectrum of $Q$,  intersects $\{0,1\}$ then
$T$ has non-trivial closed invariant subspaces.

\smallskip

By recalling that a \emph{reducing subspace} for $T$  is that which is invariant under both $T$ and $T^*$, the main result of \cite{foias} in this setting reads as follows (see \cite[Theorem 1.6]{foias}):

\medskip

\begin{theorem*}
Let $\mathcal{H}$ be a separable, infinite dimensional, complex Hilbert space and $T$ a linear bounded operator on $\mathcal{H}$ with  \textbf{positive compact imaginary part}, that is, $\Impart T=(T-T^*)/2i$ is positive semidefinite and compact. Let $Q$ be a self-adjoint operator obtained from the Aronszajn-Smith scheme verifying $\Ker Q=\Ker (I-Q)=0$. If $\sigma_p(Q)\cap (0,1)\neq\emptyset$, then $T$ has a non-trivial closed reducing subspace $M\subseteq \Ker (\Impart T)$ such that $\left.T\right|_M$ is self-adjoint. Consequently, $T$ has non-trivial closed hyperinvariant subspaces.
\end{theorem*}

\smallskip

With Foia\c{s}, Hamid, Onica and Pearcy's Theorem at hands, the aim of this manuscript is twofold. On one hand, in a broader scenario, we show in Section \ref{section 2} a characterization of the linear bounded operators with non-zero compact imaginary part $\Impart T$ having non-trivial closed reducing subspaces (Corollary \ref{cor quasi projection}) as well as a weaker version of the ``invariant subspace procedure'' \emph{\`a la  Aronszajn and Smith} for such operators (Theorem \ref{extensio AS}).

\medskip

The proof of  \cite[Theorem 1.6]{foias} shows that if $e\in \mathcal{H}\setminus \{0\}$ is an eigenvector associated to $\lambda \in \sigma_p(Q)\cap (0,1)$, the cyclic subspace
$$M=\overline{\Span \{T^n e: n\geq 0\}}$$
is reducing and is contained in the kernel of $\Impart T$, $M\subseteq \Ker (\Impart T)$. In Section \ref{section 3} we study classes of operators $T$ (with $\Impart T$ not necessarily non-negative) having such a property, namely, reducing subspaces sitting in $\Ker (\Impart T)$. This leads us to exhibit in Subsection \ref{subsection 3.1} classes of examples of quasitriangular operators $T$ with non-zero compact imaginary part (including Schatten-class compact perturbations of self-adjoint operators) lacking non-trivial closed reducing subspaces but having a large class of non-trivial closed invariant subspaces, which establishes a threshold in the application of Theorem 1.6 in \cite{foias}.

\medskip

On the other hand, motivated by the \emph{Aronszajn-Smith invariant subspace procedure}, given a (not necessarily quasitriangular) operator $T$ we consider the subclass $\mathcal{S}_T$ of operators associated to $T$ by

\begin{equation}\label{clase S_T}
\mathcal{S}_T=\{Q\in\mathcal{B}(\HH):\, (I-Q)TQ \text{ is self-adjoint} \}.
\end{equation}
Here $\mathcal{B}(\mathcal{H})$ denotes the Banach algebra of  bounded linear operators on $\mathcal{H}$.

\medskip

Trivially, both the zero operator and the identity operator belong to $\mathcal{S}_T$. In addition, if $T$ is a quasitriangular operator with non-negative compact imaginary part, it is always the case that there exists a self-adjoint $Q\in \mathcal{S}_T$ with $0\lneq Q \lneq I$ and hence, $\mathcal{S}_T$ is non-trivial (see Proposition \ref{prop 2}).

\medskip

This fact motivates the study in Section \ref{section 4} of the properties, from the standpoint of invariant subspaces, of those operators $T$ with non-negative imaginary part such that $\mathcal{S}_T$ is non-trivial. In this sense, Theorem \ref{theoautoadjunto} shows that a non-scalar multiple of the identity  $T\in \mathcal{B}(\mathcal{H})$  with $\Impart T\geq 0$ (not necessarily compact) such that there exists a self-adjoint $Q\in \mathcal{S}_T$ with $\sigma_p(Q)\cap (0,1)\neq\emptyset$ always  has non-trivial closed \emph{hyperinvariant subspaces}, that is, non-trivial closed subspaces invariant under every operator commuting with $T$.

\smallskip

Accordingly, Theorem \ref{theoautoadjunto} extends \cite[Theorem 1.6]{foias} and provides hyperinvariant subspaces for a more general class of operators. At this regard, it is worthy to remark that it is unknown whether every linear bounded operator in a separable, infinite dimensional complex Hilbert space has a non-trivial closed hyperinvariant subspace (we refer  to  \cite{Fo1, Fo2, Fo3} and \cite{Ber} concerning the structure of hyperinvariant subspace lattices).

\smallskip

Likewise, a closer look at the properties of the operators $(I-Q)TQ$ when  $Q\in \mathcal{S}_T$ allows us to deduce in Section \ref{section 5} the following equivalent statement to the \emph{Invariant Subspace Problem} (see Corollary \ref{ISP equiv}):

\begin{theorem**}
Every linear bounded operator acting on a separable, infinite dimensional, complex Hilbert space $\mathcal{H}$ has a non-trivial closed invariant subspace if and only if for each linear bounded operator $T$ there exists a self-adjoint operator $Q\in \mathcal{S}_T$, other than the zero and the identity operators.
\end{theorem**}

\smallskip

In Section \ref{section 6} we will consider operators with arbitrary imaginary part studying the class $\mathcal{S}_T$ in order to obtain conditions for the existence of invariant subspaces under $T$ as the ones obtained by Foia\c{s}, Hamid, Onica and Pearcy when $\Impart T\geq 0$. As a consequence, we will provide an alternative proof of a result due to Lomonosov (\cite[Theorem 1]{Lomonosov2}) on the existence of  real invariant subspaces for operators with compact imaginary part.

\smallskip

Finally, in Section \ref{section 7}, we take a closer look at the point spectrum of those quasitriangular operators provided in Subsection \ref{subsection 3.1}. Such operators turn out to have a matrix representation with respect to the canonical basis $\mathcal{E}=\{e_n\}_{n\in \mathbb{N}}$ in $\ell^2$ which is \emph{tridiagonal}. At this regard, it is worthy to point out that it is unknown whether every linear bounded operator with a tridiagonal matrix representation with respect to an orthonormal basis has non-trivial closed invariant subspaces. Grivaux in \cite{Grivaux} provided sufficient conditions based on moment sequences for operators (see \cite[Chapter 9]{CP11} for definition and properties) and more recently, in \cite[Section 4]{GG1} the authors have provided conditions for the existence of non-trivial closed invariant subspaces for band-diagonal operators enclosing, in particular, those of \cite{Grivaux}.

\smallskip

Throughout the rest of the manuscript, $\mathcal{H}$ will always denote an infinite dimensional separable complex  Hilbert space, $\mathcal{B}(\mathcal{H})$ the Banach algebra of all bounded linear operators on $\mathcal{H}$ and $\mathcal{K}(\mathcal{H})$ the ideal of compact operators in $\mathcal{B}(\mathcal{H})$. Likewise, given $T\in\mathcal{B}(\mathcal{H})$, the real and imaginary part of $T$ will be denoted by
$$\Rpart T=\frac{T+T^{*}}{2} \qquad \Impart T=\frac{T-T^{*}}{2i}.$$

\section{Strengthening Aronszajn-Smith theorem for \\ operators with compact imaginary parts} \label{section 2}

In this section we provide a characterization of the linear bounded operators with non-zero compact imaginary part $\Impart T$ having non-trivial closed reducing subspaces,
as well as a weaker version of the ``invariant subspace procedure'' of Aronszajn and Smith for such operators.
\smallskip

First, note that a linear bounded operator $T$ with a non-trivial reducing subspace $M$ where $T$ is self-adjoint turns out to be also quasitriangular when restricted to $M$, and next theorem would yield that this last property can be characterised for those operators with compact imaginary part in terms of sequences of projections as in the Aronszajn-Smith procedure.

\smallskip

\begin{theorem}\label{quasi projection}
An operator $T\in\mathcal{B}(\mathcal{H})$ has a non-trivial closed invariant subspace $M$ such that $\left. T\right|_M$ is quasitriangular  if and only if there exists an increasing sequence of finite-rank orthogonal projections $\{P_n\}_{n\in \mathbb{N}}$ converging strongly to a non-trivial projection $P$ such that $\|(I-P_n)TP_n\|\rightarrow 0$ as $n\to\infty$.
\end{theorem}

\smallskip

\begin{proof}
Assume $M$ is a non-trivial closed invariant subspace such that $\left. T\right|_M$ is quasitriangular  and let $P_M$ be the orthogonal projection onto $M$. Since $\left. T\right|_M\in\mathcal{B}(M)$ is quasitriangular, there exists an increasing sequence of finite-rank orthogonal projections $\{Q_n\}_{n\in \mathbb{N}}\subseteq \mathcal{B}(M)$ converging strongly to the identity operator in $M$, $\left. I\right|_M$ such that
$$\|(I_M-Q_n)\left. T\right|_M Q_n\|\rightarrow 0 \text{ as } n\to\infty.$$
\smallskip

\noindent Let us write $\mathcal{H}=M\oplus M^\perp$ and consider the linear bounded operators with respect to such decomposition
$$P_n=\begin{pmatrix}
Q_n & 0 \\
0 & 0
\end{pmatrix}$$
for $n\in\mathbb{N}$. Clearly, the sequence $\{P_n\}_{n\in \mathbb{N}}$ consists of  finite-rank orthogonal projections  in $\mathcal{H}$ con\-ver\-ging strongly to $P_M$. Moreover,
$$(I-P_n)TP_n= \begin{pmatrix}
(I_M-Q_n)\left. T\right|_M Q_n & 0\\
0 & 0
\end{pmatrix}$$
for $n\in\mathbb{N},$ so $(I-P_n)TP_n$ converges to $0$ in norm.

\smallskip

For the converse, suppose that $\{P_n\}_{n\in \mathbb{N}}$ is an increasing sequence of finite-rank orthogonal projections converging strongly to a non-trivial projection $P$ satisfying  $\|(I-P_n)TP_n\|\rightarrow 0$ as $n\to \infty$. Let $M=P(\mathcal{H})$ and note that $(I-P_M)TP_M=0$. Hence, $M$ is a non-trivial closed invariant subspace for $T$ and taking  $Q_n=P_n\vert_M \in\mathcal{B}(M)$ for each $n\in \mathbb{N}$, it follows $\{Q_n\}_{n\in \mathbb{N}}$ is an increasing sequence of projections converging strongly to the identity in $M$ and
$$\|(I_M-Q_n) T\vert_M Q_n\|=\|(P_M-P_n\vert_M )T\vert_M P_n\vert_M\|=\|(I-P_n)TP_n\|\rightarrow 0$$
as $n\to\infty$, which concludes the proof.
\end{proof}

\smallskip

In the setting of operators with compact imaginary part, Theorem \ref{quasi projection} yields the following characterization when reducing subspaces are considered.

\smallskip

\begin{cor} \label{cor quasi projection}%
Let $T\in\mathcal{B}(\mathcal{H})$ be an operator with compact imaginary part. Then $T$ has a non-trivial closed reducing subspace if and only if there exists an increasing sequence of finite-rank orthogonal projections $\{P_n\}_{n\in \mathbb{N}}$ converging strongly to a non-trivial projection $P$ such that $\|P_n T- T P_n\|\rightarrow 0$ as $n\to\infty$.
\end{cor}

\begin{proof}
Suppose $M$ is a non-trivial reducing subspace for $T$. Since $\left. T\right|_M = \left. \Rpart T\right|_M +i \left. \Impart T\right|_M$ with $\left. \Rpart T\right|_M$ and $\left. \Impart T\right|_M$ self-adjoint and $\left. \Impart T\right|_M$ compact,  there exists an increasing sequence of finite-rank orthogonal projections $\{Q_n\}_{n\in \mathbb{N}}\subset \mathcal{B}(M)$ converging strongly  to $\left. I\right|_M$ such that
$$\|Q_n\left. T\right|_M-\left. T\right|_M Q_n\|\rightarrow 0$$
as $n\to\infty$.

Let us write $\mathcal{H}=M\oplus M^\perp$ and express $T$ with respect to that decomposition as
$$\begin{pmatrix}
\left. T\right|_M & 0\\
0 & \left. T\right|_{M^{\perp}}\\
\end{pmatrix}.$$
By defining
$$P_n=\begin{pmatrix}
Q_n & 0\\
0& 0
\end{pmatrix},$$
for $n\in \mathbb{N}$, the sequence $\{P_n\}_{n\in \mathbb{N}}$ consists of finite-rank orthogonal projections which converges strongly to a non-trivial projection $P$ and satisfies
 $$\|P_nT-TP_n\|=\left\|\begin{pmatrix}
 Q_n\left. T\right|_M- \left. T\right|_MQ_n & 0\\
 0 & 0
 \end{pmatrix}\right\|.$$
From here, the sufficient condition is proved.

\smallskip

On the other hand, the necessity of the condition also follows since if such a sequence exists, $M=P (\mathcal{H})$ is a non-trivial reducing subspace for $T$.
\end{proof}

By recalling the subclass $\mathcal{S}_T$ of operators defined in \eqref{clase S_T} in the Introduction,
\begin{equation*}
\mathcal{S}_T=\{Q\in\mathcal{B}(\HH):\, (I-Q)TQ \text{ is self-adjoint} \}.
\end{equation*}
The next lemma provides when $(I-Q)TQ$  is self-adjoint in terms of $\Rpart T$ and $\Impart T$:

\medskip

\begin{lemma}\label{lema 1}
If $T$ and $Q$ are linear bounded operators in $\mathcal{H}$, the operator $(I-Q)TQ$ is self-adjoint if and only if
\begin{equation}\label{eq1ext}
Q^{*}\Rpart T (I-Q^*)-(I-Q)\Rpart T\, Q= i\left ( Q^{*}\Impart T (I-Q^*)+(I-Q)\Impart T\, Q \right ).
\end{equation}
\end{lemma}

\smallskip

The proof is a direct computation and we omit it.

\smallskip

With Lemma \ref{lema 1} at hands, it is possible to show that $\mathcal{S}_T$ always contains a self-adjoint operator different from $0$ and $I$ whenever $T$ is a quasitriangular operator with  compact imaginary part.

\smallskip

\begin{prop}\label{prop 2}
Let $T\in\mathcal{B}(\mathcal{H})$ be a quasitriangular operator with compact imaginary part and $Q$ the linear bounded operator obtained upon applying the Aronszajn-Smith procedure. Then $(I-Q)TQ$ is self-adjoint and, therefore, $Q\in \mathcal{S}_T$.
\end{prop}

\begin{proof}
Since $T$ is quasitriangular, given a sequence of finite-rank orthogonal projections $\{P_n\}_{n\in \mathbb{N}}$ converging to $I$  in the strong operator topology and such that $\|(I-P_n)TP_n\|\rightarrow 0$ as $n\to \infty$, by the Aronszajn-Smith procedure (\cite[Lemma 5.2]{radjavi}), there exist a subsequence $\{P_{n_k}\}_{k\in \mathbb{N}}$ of $\{P_n\}_{n\in \mathbb{N}}$ and a sequence of finite-rank projections $\{Q_{n_k}\}_{k\in \mathbb{N}}$ satisfying
\begin{itemize}
\item $Q_{n_k}\leq P_{n_k}$ for every $k\in\mathbb{N}$,
\item $Q_{n_k}$ converges  to a self-adjoint operator $Q$ in the weak operator topology,
\item $0\lneq Q \lneq I$,
\item $\|(I-Q_{n_k})TQ_{n_k}\|\longrightarrow 0$ as $k\to\infty$.
\end{itemize}
Let us denote the sequence $\{Q_{n_k}\}_{k\in \mathbb{N}}$ by $\{Q_n\}_{n\in \mathbb{N}}$, for the sake of simplicity.

\smallskip

Note that $Q_n T Q_n =P_n T Q_n$ for every $n$, so $Q_nTQ_n$ converges weakly to $T Q$, and $Q_n T^{*}Q_n$ converges to $QT^{*}$. Since $\Impart T$ is compact (so $Q_n\, \Impart T\, Q_n$ goes weakly to $Q\, \Impart T\, Q$) it follows
$$2iQ\Impart TQ=TQ-QT^{*},$$
or, equivalently,
$$Q\, \Rpart T-\Rpart T\, Q = i(\Impart T\, Q+Q \,\Impart T)-2iQ\Impart T\, Q,$$
and $(I-Q)TQ$ turns out to be self-adjoint by \eqref{eq1ext}, which proves Proposition \ref{prop 2}.
\end{proof}

\smallskip

The next theorem states, in particular, that if $T$ is quasitriangular with non-negative compact imaginary part and $Q$, obtained through the Aronszajn-Smith theorem, commutes with $\Rpart T$, then $T$ has non-trivial reducing subspaces. We state it in its full generality.

\smallskip

\begin{theorem}
Let $T\in\mathcal{B}(\mathcal{H})$ with non-negative compact imaginary part. If $Q\in\mathcal{S}_T$ is a self-adjoint operator different from $0$ and $I$ and $Q\Rpart T=\Rpart T Q$ then $T$ has a non-trivial reducing subspace. Moreover, if $\Impart T$ is injective, then $Q$ is a projection.
\end{theorem}

\begin{proof}
Since $Q\Rpart T=\Rpart T Q$ and the imaginary part of $T$ is compact we have $(I-Q)\Impart T Q$ is a skew-symmetric compact operator. This implies it is diagonalizable.

Let $\lambda\in\mathbb{C}$ be one of its purely-imaginary eigenvalues with $x\in\mathcal{H}$ as an associated eigenvector.

Then
$$\lambda \langle Qx,x\rangle =\langle (I-Q)\Impart T Qx,Qx\rangle =\langle (I-Q)Q\Impart TQx,x \rangle.$$

Taking adjoints, we get
$$-\lambda \langle Qx,x\rangle = \langle Q\Impart T Q(I-Q)x,x\rangle,$$
and adding both expressions it follows
\begin{equation}\label{eq7}
\langle Q\Impart T Q(I-Q)x,x\rangle + \langle (I-Q)Q\Impart T Qx,x\rangle=0.
\end{equation}

Next, since $(I-Q)\Impart TQ=-Q\Impart T(I-Q)$ we get (after applying $Q$ at both sides)
$$(I-Q)Q\Impart T Q^2=-Q^2\Impart T Q(I-Q),$$
so $Q\Impart T Q^2+Q^2\Impart T Q=2Q^2\Impart T Q^2$.

This, together with \eqref{eq7}, implies
$$\langle Q\Impart T Qx,x\rangle = \langle Q^2\Impart T Q^2x,x\rangle.$$

Then we get
$$\langle Q(I-Q)\Impart T Q(I-Q)x,x\rangle = \langle Q\Impart T Qx,x\rangle + \langle Q^2\Impart T Q^2x,x\rangle - \langle Q^2\Impart T Qx,x\rangle - \langle Q\Impart T Q^2x,x\rangle =0.$$

Since $\Impart T \geq 0$, it follows that $\Impart T Q(I-Q)x=0$. Now, taking into account that the eigenvectors of $(I-Q)\Impart T Q$ span $\mathcal{H}$, it follows that $\Impart T Q(I-Q)=0$.

\smallskip

Thus, in the case $\Impart T$ were injective this would imply $Q(I-Q)=0$ and $Q=Q^2$ (that is, $Q$ would be a projection).

\smallskip
Now consider the general case. First, if $\Impart T=0$ then clearly $T$ has a non-trivial reducing subspace. Assume then $\Impart T \neq 0$. Since $\Impart T Q(I-Q)=0$, then either $\Ker(I-Q)\neq 0$ or $\Ker Q\neq 0$. Since whichever of them is non-zero is non-trivial closed invariant subspace for $\Impart T$ and $\Rpart T$ (recall $Q\Rpart T=\Rpart TQ$ and $(I-Q)\Impart T Q+Q\Impart T (I-Q)=0$), it follows that $T$ has non-trivial reducing subspaces.
\end{proof}

\smallskip

For operators with compact imaginary parts, the next theorem weakens the Aronszajn-Smith approach.

\begin{theorem}\label{extensio AS}
Let $T\in \mathcal{B}(\mathcal{H})$ with compact imaginary part. Then, a self--adjoint operator $Q$ belongs to $\mathcal{S}_T$ if and only if there exists a sequence of self--adjoint operators $\{Q_n\}_{n\in\mathbb{N}}$ converging to $Q$ in the weak operator topology such that the sequence of operators
$$(I-Q_n)TQ_n$$
converges to a self--adjoint operator in the weak operator topology as $n\to\infty$. Moreover, the operators $\{Q_n\}_{n\in\mathbb{N}}$ can be taken to be of finite rank. In the case $Q$ is a positive contraction, the operators $\{Q_n\}_{n\in\mathbb{N}}$ can additionally be assumed to be orthogonal projections.
\end{theorem}

\medskip

\begin{proof}
First, assume
$$Q_nTQ_n-TQ_n\overset{\text{WOT}}{\longrightarrow} R$$
as $n\to \infty$ where $R$ is a self-adjoint operator, with $Q_n$ converging weakly to $Q$.

Since $TQ_n$ converges weakly to $TQ$, it follows $Q_nTQ_n\overset{\text{WOT}}{\longrightarrow} TQ+R$ and $Q_n\Rpart T \,Q_n$ converges weakly to $TQ-iQ\Impart T Q+R$ since $\Impart T$ is compact (so $Q_n\Impart T Q_n$ converges weakly to $Q\Impart T\, Q$). Hence, this last operator is self-adjoint, implying
$$TQ-iQ\Impart TQ+R=QT^{*}+i Q\Impart T \,Q+R$$
which yields
$$(I-Q)T Q=QT^{*}(I-Q).$$
Accordingly, $Q\in\mathcal{S}_T$.

\smallskip

On the other hand, if $Q\in\mathcal{S}_T$ is self-adjoint and $Q^{+}$ and $Q^{-}$ denote the positive and negative part of $Q$ such that $Q=Q^{+}-Q^{-}$, then there exist sequences of finite-rank projections $\{Q_n^{+}\}_{n\in\mathbb{N}}$, $\{Q_n^{-}\}_{n\in\mathbb{N}}$ such that
$$\max\{\|Q\|,1\}Q_n^{+}\overset{\text{WOT}}{\longrightarrow}Q^{+} \text{ and } \max\{\|Q\|,1\} Q_n^{-}\overset{\text{WOT}}{\longrightarrow}Q^{-}$$
as $n\to\infty.$
Therefore, the sequence of self-adjoint operators $$\{\max\{\|Q\|,1\}(Q_n^{+}-Q_n^{-})\}_{n\in\mathbb{N}}$$
converges to $Q$ in the weak operator topology. For the sake of simplicity, let us denote this sequence by $\{Q_n\}_{n\in\mathbb{N}}$.

\smallskip

Since  $\{Q_n\Rpart TQ_n\}_{n\in\mathbb{N}}$ is a uniformly bounded sequence of self-adjoint operators, we can assume (by taking a subsequence if necessary) that it converges to a self-adjoint operator $R$ in the weak operator topology.

\smallskip

Hence, $ TQ_n-Q_nTQ_n$ converges to $TQ-iQ\Impart T Q-R$ in the weak operator topology, and, since both $R$ and $TQ-iQ\Impart TQ$ are self-adjoint operators because $Q\in\mathcal{S}_T$ by assumption, the statement follows.
\end{proof}

\medskip

\begin{rem}
Given a sequence $\{P_n\}_{n\in\N}$ of orthogonal projections converging strongly to the identity, note that, under the hypotheses of Theorem \ref{extensio AS}, if there exists a sequence of self-adjoint operators $\{Q_n\}_{n\in \mathbb{N}}$ converging to an operator $Q$ in the weak operator topology such that
$$Q_nTQ_n-P_nTQ_n\overset{WOT}{\longrightarrow} 0$$
as $n\to \infty$, then $(I-Q)TQ$ is self-adjoint and, therefore, $Q\in \mathcal{S}_T$.
\end{rem}

\section{On the theorem of Foia\c{s}, Hamid, Onica and Pearcy: a closer look}\label{section 3}

In this section we first study classes of operators $T=\Rpart T+i\, \Impart T$, where $\Impart T$ is not necessarily positive, having non-trivial reducing subspaces $M$ as in Foia\c{s}, Hamid, Onica and Pearcy's theorem, that is, $\Impart T$ vanishes on $M$.
As mentioned in the Introduction, the proof of  \cite[Theorem 1.6]{foias} shows that if $e\in \mathcal{H}\setminus \{0\}$ is an eigenvector associated to $\lambda \in \sigma_p(Q)\cap (0,1)$, the cyclic subspace
$$M=\overline{\Span \{T^n e: n\geq 0\}}$$
is reducing and $M\subseteq \Ker (\Impart T)$.

After that,  we will exhibit a large class of  quasitriangular operators $T$  with non-zero compact imaginary part lacking reducing subspaces, but with a rich lattice of non-trivial closed invariant subspaces, answering, in particular, a question of Foia\c{s}, Hamid, Onica and Pearcy regarding the positiveness assumption in  \cite[Theorem 1.6]{foias}.

\smallskip

The next result characterizes in this setting those operators with diagonalizable real part:

\begin{theorem}%
Let $T\in \mathcal{B}(\mathcal{H})$ such that $\Rpart T$ is diagonalizable. Then $T$ has a non-trivial reducing subspace  $M\subseteq \Ker (\Impart T)$ if and only if there exists some non-zero vector $x\in\mathcal{H}$ such that $\Impart T x=0$ and $\Rpart T x=\lambda x$ for some $\lambda\in\mathbb{R}$.
\end{theorem}

\begin{proof}
It is clear that if there exists such a non-zero vector, $\Span\{x\}$ is a non-trivial reducing subspace for $T$ contained in $\Ker(\Impart T)$.

On the other side, if $M$ is a reducing subspace of $T$ contained in $\Ker(\Impart T)$, then $M$ is a reducing subspace for $\Rpart T$, which is a diagonal self-adjoint operator. Accordingly, $M$ is spanned by eigenvectors (see \cite[Theorem 1.25]{radjavi}, for instance) and considering any of such eigenvectors in $M$, the result follows.
\end{proof}

\smallskip

A first step in studying operators $T$ with compact imaginary parts is to consider those where $\Impart T$ is of finite rank. The next theorem deals first with the rank-one case:

\smallskip

\begin{theorem}\label{vectoruxu}
Let $u\in\mathcal{H}$ be a non-zero vector and $T\in \mathcal{B}(\mathcal{H})$  with $\Impart T= \lambda\, u\otimes u$, where $\lambda$ is a non-zero real number. The operator $T$ has a non-trivial closed reducing subspace  $M\subseteq \Ker(\Impart T)$ if and only if $u$ is orthogonal to a non-trivial closed invariant subspace of $\Rpart T$.
\end{theorem}

\begin{proof}
First, note that if there exists a non-trivial closed invariant subspace $N$ for $\Rpart T$ such that $u\perp N$, for any $x\in N$
$$\Impart T x= \lambda \langle x,u\rangle u= 0,$$
so $N$ is a non-trivial reducing subspace contained in the kernel of $\Impart T$.

\smallskip

Conversely, if there exists a non-trivial reducing subspace $N\subseteq \Ker(\Impart T)=\{u\}^{\perp}$, given any $x\in N$ we have $x\perp u$ and $Tx=\Rpart T x \in N$. By induction $T^n x =(\Rpart T)^n x \in N\subseteq \{u\}^\perp$ for every $n\in\mathbb{N}$ and
$$\overline{\Span\{(\Rpart T)^n\, x:\; n\geq 0\}}$$
is a non-trivial closed invariant subspace for $\Rpart T$ which is orthogonal to $u$.
\end{proof}

The following corollary concerns the case where $\Impart T$ is a finite-rank operator, and its proof follows that of Theorem \ref{vectoruxu}.

\begin{cor}%
Let $\{u_i\}_{i=1}^n\subset\mathcal{H}$ be linearly independent vectors and $T\in \mathcal{B}(\mathcal{H})$  with $\Impart T= \sum_{i=1}^n \lambda_i u_i\otimes u_i$, where $\lambda_i\in \mathbb{R}\setminus \{0\}$ for $1\leq i\leq n$. Then, the operator $T$ has a non-trivial reducing subspace  $M\subseteq \Ker (\Impart T)$ if and only if the subspace $\Span\{u_1,\dots,u_n\}$  is orthogonal to a non-trivial invariant subspace of $\Rpart T$.
\end{cor}

\begin{rem}
In this context, we note that in \cite{GG2}, the authors studied the existence of reducing subspaces for rank-one perturbations of diagonal operators $T=D + u\otimes v$ and, in general, of normal operators of uniform multiplicity one. There, the spectral picture played a significant role in order to prove the existence of general reducing subspaces whenever $T$ is not normal, that is, $T$ does not commute with its adjoint. The most extreme case turned out to be when the spectrum of $T=D + u\otimes v$ (uniquely determined by such expression) was contained in a line, since in such a case $T$ had a reducing subspace if and only if $T$ was normal. Indeed, the authors exhibit operators within this class being decomposable (even \emph{strongly decomposable}) with no reducing subspaces (see \cite[Section 2]{GG2}).
\end{rem}

\smallskip

\begin{rem}
Normal operators  within the class of rank-one perturbations of normal operators were characterized by Ionascu in \cite[Proposition 3.1]{I01}. Clearly the existence of reducing subspaces is trivial for normal operators, since the spectral measure provides plenty of projections commuting with the operator.
In the setting of Theorem \ref{vectoruxu}, Ionascu theorem states that $T$ is normal if and only if $u$ is an eigenvector of $\Rpart T$.
\end{rem}



\smallskip

Our next goal is exhibiting classes of examples of quasitriangular operators $T$ with non-zero compact imaginary part either lacking non-trivial closed reducing subspaces or having reducing subspaces not fitting in the scheme of \cite[Theorem 1.6]{foias}, namely,  such that $\Impart T$ vanishes on them.

\subsection{On Foia\c{s}, Hamid, Onica and Pearcy's Theorem: a threshold} \label{subsection 3.1}

In order to present the aforementioned examples, we start by recalling that given a bounded non-null sequence of complex numbers
$\Lambda=\{\lambda_n\}_{n\in\mathbb{N}}$, the diagonal operator $D_{\Lambda}$ with respect to an orthonormal basis $\mathcal{E}=\{e_n\}_{n\in\mathbb{N}}$ is given by
$$D_{\Lambda} e_n=\lambda_n e_n \qquad (n\in\mathbb{N}),$$
and its spectrum is $\sigma(D_{\Lambda})=\overline{\Lambda}$. Trivially, if $\Lambda$ is a sequence of non-negative real numbers, $D_{\Lambda}$ is a non-negative self-adjoint operator.

\smallskip

The next theorem shows operators $T$ with non-zero compact imaginary parts lacking non-trivial reducing subspaces $M$ such that $\Impart T$ vanishes on $M$, unless $T$ is self-adjoint or it has an eigenvalue.

\smallskip

\begin{theorem}\label{densidadorbitacorolario}
Let $\mathcal{E}=\{e_n\}_{n\in\mathbb{N}}$ denote the canonical basis of $\ell^2$, $S$ the unilateral shift of index one and $D_\Lambda$ a diagonal operator with respect to $\mathcal{E}$ associated to a bounded non-null sequence $\Lambda$ with spectrum $\sigma(D_\Lambda)\subseteq\mathbb{R}$.  Then the linear bounded operator
$$T_\Lambda = S+S^{*}+iD_\Lambda$$
does not have a non-trivial closed reducing subspace $M\subseteq \Ker (\Impart T_\Lambda)$.
\end{theorem}

In order to prove Theorem \ref{densidadorbitacorolario}, we require the following auxiliary result which states that every vector of the canonical basis is cyclic for $S+S^{*}$ in $\ell^2$.

\smallskip

\begin{lemma} \label{densidadorbita}%
Let $\mathcal{E}=\{e_n\}_{n\in\mathbb{N}}$ denote the canonical basis of $\ell^2$ and $S$ the unilateral shift of index one. Then, for every $m\in\mathbb{N}$,
$$\ell^2 = \overline{\Span\{(S+S^{*})^n e_m: n\geq 0\}}.$$
\end{lemma}

\smallskip

\begin{proof}
Clearly, $e_1$ is a cyclic vector for $S+S^{*}$. So, fix $m\geq 2$ and denote by
$$M_m=\overline{\Span\{(S+S^{*})^n e_m: n\geq 0\}}.$$
We are going to show $e_1\in M_m$ and the result would follow straightforward.

\smallskip

First, note $(S+S^{*})e_m=e_{m+1}+e_{m-1}$, so the vector $v_1^{(m)}=e_{m+1}+e_{m-1}$ belongs to $M_m$. Moreover, since $M_m$ is invariant under $S+S^{*}$ $$v_2^{(m)}=(S+S^{*})v_1^{(m)}-2e_m=e_{m+2}+e_{m-2}\in M_m$$
for $m>2$ as well. Indeed,
$$\left \{  \begin{array}{ll}
e_4\in M_m & \text{ if } m=2\\
\noalign{\medskip}
v_2^{(m)}=e_{m+2}+e_{m-2}& \text{ if } m>2.
\end{array}
\right.
$$

\noindent Assume, for a moment, that $m\geq 3$ and that we have proved
$$v_j^{(m)}=e_{m+j}+e_{m-j} \in M_m$$
for  $j=1,\cdots, \ell$ for some  $1\leq \ell\leq m-2$. Then, we would have that
$$v_{\ell+1}^{(m)}=e_{m+\ell+1}+e_{m-\ell-1}=(S+S^{*})v_{\ell}^{(m)}-v_{\ell-1}^{(m)}$$
belongs to $M_m$, as well.

\smallskip

Accordingly, for every $m\geq 3$ the collection of vectors
$$\{v_j^{(m)}\}_{j=1}^{m-1}=\{e_{m+j}+e_{m-j}\}_{j=1}^{m-1}$$
belongs to $M_m$. In addition, since
$$(S+S^{*})v_{m-1}^{(m)}= (S+S^{*})(e_{2m-1}+e_1)=e_{2m}+v_{m-2}^{(m)}$$
it follows that $e_{2m}$ belongs to $M_m$, as well.

\smallskip

Hence, arguing analogously, the collection of vectors $\{v_j^{(2m)}\}_{j=1}^{m-1}=\{e_{2m-j}+e_{2m+j}\}_{j=1}^{m-1}$ is contained in $M_m$. This implies
$$w_1:=e_1-e_{2m+1}=(e_1+e_{2m-1})-(e_{2m-1}+e_{2m+1})= v_{m-1}^{(m)}-v_1^{(2m)} \in M_m.$$

Likewise, since
$$(S+S^{*})(v_{m-1}^{(2m)})=(S+S^{*})(e_{m+1}+e_{3m-1})=e_{m+2}+e_{3m}+e_{m}+e_{3m-2}= e_{3m}+e_{m}+ v_{m-2}^{(2m)},$$
it follows $e_{3m}$ belongs to $M_m$ and, hence, one deduces that $\{v_j^{(3m)}\}_{j=1}^{m-1}=\{e_{3m-j}+e_{3m+j}\}_{j=1}^{m-1}\subset M_m$. In addition,
since
$$(S+S^{*})v_{m-1}^{(3m)}=(S+S^{*})(e_{2m+1}+e_{4m-1})=e_{2m}+e_{4m}+v_{m-2}^{(3m)},$$
it follows that $e_{4m}$ belongs to $M_m$, so also $\{v_j^{(4m)}\}_{j=1}^{m-1}=\{e_{4m-j}+e_{4m+j}\}_{j=1}^{m-1}\subset M_m$.

Then
$$w_2:=e_1-e_{4m+1}=(e_1-e_{2m+1})+(e_{2m+1}+e_{4m-1})-(e_{4m-1}+e_{4m+1})=w_1+v_{m-1}^{(3m)}-v_1^{(4m)}\in M_m.$$

\smallskip

Arguing analogously, we deduce that the vectors
$$w_k:=e_1-e_{2km+1}, \qquad k\geq 1$$
belong to $M_m$. Since the sequence $e_{2km+1}$ converges weakly to $0$ as $k\to \infty$, it follows $e_1\in M_m$, as we wished to prove.
\end{proof}

We are now in position of proving Theorem \ref{densidadorbitacorolario}.

\medskip

\begin{demode}\emph{Theorem \ref{densidadorbitacorolario}}
Let $\Lambda$ be a fixed bounded sequence of real numbers and $D_\Lambda$ the associated diagonal operator with respect to the canonical basis. Assume $M$ is a non-trivial closed reducing subspace for $T_{\Lambda}$ such that $M\subseteq \Ker (\Impart T_\Lambda)= \Ker (D_\Lambda)$. That is, given a non-zero $\x\in M$, it follows
$$(\Impart T_\Lambda)(\Rpart T_\Lambda)^n \x = (D_\Lambda)(S+S^*)^n \x =0$$
for every $n\geq 0$. Hence,  $(S+S^{*})^n\x$ belongs to the subspace generated by those elements of the canonical basis such that $D_\Lambda e_n=0$ for each $n\in\N$.

\smallskip

From here, it follows that $\Lambda$ is the null-sequence. Indeed, if there existed a non-zero $\lambda_{m_0}\in \Lambda$, since
$$\langle (S+S^{*})^n \x, e_{m_0}\rangle =0$$
for every $n\geq 0$, the canonical vector $e_{m_0}$ would be non-cyclic for $S+S^*$, which contradicts Lemma \ref{densidadorbita}. Thus, $T_{\Lambda}=S+S^*$ is self-adjoint, which proves the theorem.
\end{demode}

The next corollary says that if the sequence $\Lambda$ is an eventually constant non-zero sequence, then $T_\Lambda = (S+S^{*})+iD_\Lambda$ lacks reducing subspaces, namely, it is \emph{irreducible}. In particular, taking the sequence $\Lambda=\{1,0, 0, \cdots\}$, the operator $T_\Lambda = (S+S^{*})+iD_\Lambda$ is a quasitriangular operator with non-negative compact imaginary part which is irreducible but has a non-trivial lattice of invariant subspaces (see \cite[Corollary 6.15]{radjavi}, for instance).
According to Foia\c{s}, Hamid, Onica and Pearcy's Theorem, if $Q$ is the self-adjoint operator obtained from the Aronszajn-Smith scheme verifying $\Ker Q=\Ker (I-Q)=0$, it must be $\sigma_p(Q)\cap (0,1)=\emptyset$.  Obviously, the same argument applies when $D_\Lambda$ is a finite rank operator.

\begin{cor}\label{churroconstante}
Let $\mathcal{E}=\{e_n\}_{n\in\mathbb{N}}$ denote the canonical basis of $\ell^2$, $S$ the unilateral shift of index one and $D_\Lambda$ a diagonal operator with respect to $\mathcal{E}$ associated to a bounded sequence $\Lambda$ with spectrum $\sigma(D_\Lambda)\subseteq\mathbb{R}$.  Suppose there exists some $\lambda_{m_0}\in\Lambda$ such that $\Ker(D_\Lambda-\lambda_{m_0} I)=\overline{\text{span}}\{e_n:n\geq m_0\}$ and $D_\Lambda$ is not a multiple of the identity operator. Then $T_\Lambda = (S+S^{*})+iD_\Lambda$ is irreducible.
\end{cor}

\begin{proof}
Let $\Lambda=\{\lambda_n\}_{n\in\mathbb{N}}$ denote the sequence of (not necessarily different) eigenvalues of $D_\Lambda$, namely, the elements of the sequence are repeated according to their multiplicity.

Assume, by contradiction, that $M$ is a non-trivial reducing subspace for $T_{\Lambda}$. Since it is an invariant subspace for $D_\Lambda$, it must be spanned by eigenvectors of $D_\Lambda$. Moreover, since $M$ is non-trivial,  Lemma \ref{densidadorbita} implies there must exist a non-zero vector $\x\in M$ such that
$$D_\Lambda \x = \lambda_{m_0}\x \quad \text{ and } \quad \langle \x, e_{m_0}\rangle \neq 0,$$
(since otherwise $e_{m_0}\in M^{\perp}$ and this would imply $M=0$). That is, $\x = \sum_{j\geq m_0} \alpha_j e_j$ with $\{\alpha_j\}\in \ell^2$ and $\alpha_{m_0}\neq 0$.

\smallskip

Note that $m_0\geq 2$, since otherwise $D_\Lambda$ would be a multiple of the identity. Then
$$(S+S^{*})\x = \alpha_{m_0}e_{m_0-1}+ \x_0 \in M,$$
where $\x_0\in\Ker(D_\Lambda -\lambda_{m_0}I)$.

\smallskip
Then $e_{m_0-1}\in M$, since $\lambda_{m_0-1}\neq \lambda_{m_0}$. Lemma \ref{densidadorbita} implies $M=\mathcal{H}$, which  contradicts $M$ being non-trivial.
\end{proof}

\medskip

\begin{theorem}\label{irreduciblediagonaldimensionfinita}
Let $\mathcal{E}=\{e_n\}_{n\in\mathbb{N}}$ denote the canonical basis of $\ell^2$, $S$ the unilateral shift of index one and let $D_\Lambda$ be the diagonal operator with respect to $\mathcal{E}$ associated to a bounded sequence $\Lambda$ with spectrum $\sigma(D_\Lambda)\subseteq\mathbb{R}$.  Suppose that there exists some $m_0\in\mathbb{N}$ such that $\Ker(D_\Lambda -\lambda_{m_0}I)$ is finite-dimensional. Then $T_\Lambda=S+S^{*}+iD_\Lambda$ is irreducible.
\end{theorem}

Note that if $D_{\Lambda}$ is a compact operator in the Schatten class $\mathcal{C}_p$ for $p\geq 1$, the operator $T_{\Lambda}$ has plenty of non-trivial closed invariant subspaces (see \cite[Corollary 6.15]{radjavi}, for instance). Accordingly, with both Theorems \ref{densidadorbitacorolario} and  \ref{irreduciblediagonaldimensionfinita} at hands, there exist plenty of  examples of quasitriangular operators with non-zero (non-negative) compact imaginary part, non-trivial lattice of closed invariant subspaces and lacking reducing subspaces: in the case of Theorem \ref{densidadorbitacorolario} subspaces verifying $M\subseteq\Ker (\Impart T_{\Lambda})$; while in the case of Theorem \ref{irreduciblediagonaldimensionfinita}, any kind of non-trivial reducing subspaces.

\begin{rem} \label{remark 3.10}
It is worthy to note that given a bounded non-null sequence of complex numbers
$\Lambda$, the operator $T_{\Lambda}=S+S^{*} + iD_{\Lambda}$ has a matrix representation with respect to $\mathcal{E}$ which is \emph{tridiagonal}. As mentioned in the Introduction,  it is unknown whether every linear bounded operator with a tridiagonal matrix representation with respect to an orthonormal basis has non-trivial closed invariant subspaces.  In \cite[Section 4]{GG1} the authors have provided conditions for the existence of non-trivial closed invariant subspaces for band-diagonal operators  and in this setting,  if $D_{\Lambda}$ is a diagonal operator with $\sigma(i D_{\Lambda})\subset \mathbb{R}_+=[0,+\infty)$, then $T_{\Lambda}$ meets the criteria and have plenty of non-trivial closed invariant subspaces.
\end{rem}

\medskip

\begin{demode}\emph{Theorem \ref{irreduciblediagonaldimensionfinita}.}
Let us assume that there exists some $m_0\in\mathbb{N}$ such that $\Ker(D_\Lambda -\lambda_{m_0}I)$ is finite-dimensional. We will argue by contradiction, assuming that $M$ is a non-trivial reducing subspace for $T_\Lambda$. Then $M$ is also reducing for $D_\Lambda$, and since $D_\Lambda$ is self-adjoint,  it is spanned by eigenvectors of $D_\Lambda$.

\smallskip

In order to illustrate the strategy of the proof, we will first discuss the cases when $\dim\Ker (D_\Lambda-\lambda_{m_0}I)=1$ and $\dim\Ker (D_\Lambda-\lambda_{m_0}I)=2$.

\smallskip

In the one-dimensional case, we have $\Ker(D_\Lambda-\lambda_{m_0}I)=\Span\{e_{m_0}\}$ and there are only two possible cases since $M$ is spanned by eigenvectors of $D_\Lambda$: either $e_{m_0}\in M$ or $e_{m_0}\in M^\perp$. In both cases Lemma \ref{densidadorbita} implies that $M$ is trivial, a contradiction.

\smallskip

In the two-dimensional case we have to consider two cases, depending on whether the basic elements in $\Ker(D_\Lambda-\lambda_{m_0}I)$ are either \emph{consecutive} or not:

\begin{enumerate}
\item[(a)] $\Ker(D_\Lambda-\lambda_{m_0}I)=\Span\{e_{n_0},e_{n_0+1}\}$ for some $n_0\in\mathbb{N}$.
\item[(b)] $\Ker(D_\Lambda-\lambda_{m_0}I)=\Span\{e_{n_0},e_{n_0+\ell_0}\}$ for some $n_0\in\mathbb{N}$ and some $\ell_0\geq 2$.
\end{enumerate}

\medskip

\noindent \textbf{\underline{Case (a)}}: \emph{Consecutive indexes.}

\smallskip

In this case, Lemma \ref{densidadorbita} implies that there must exist some $v\in M$ such that $v=\alpha_1e_{n_0} +\alpha_2e_{n_0+1}$ with $\alpha_2\neq 0$ (if this were not the case, then $e_{n_0+1}$ would belong to $M^\perp$ and once again, Lemma \ref{densidadorbita}, would imply $M=\{0\}$). Without loss of generality, we may assume that $\alpha_2=1$, and therefore $v=\alpha_1e_{n_0}+ e_{n_0+1}$.

\smallskip

Note that if $n_0=1$, then
$$(S+S^{*})v=e_1+\alpha_1 e_2+e_3$$
so $e_3\in M$ and, hence, $M=\ell^2$ by Lemma \ref{densidadorbita}.

\smallskip

So, suppose that $n_0\geq 2$. Then,
$$(S+S^{*})v=\alpha_1 e_{n_0-1}+e_{n_0}+\alpha_1 e_{n_0+1}+ e_{n_0+2},$$
which leads to
$$w_1:=\alpha_1 e_{n_0-1}+ e_{n_0+2}\in M.$$

\smallskip

Let us denote by $P_{\leq n_0-1}$ the orthogonal projection  onto the subspace $L_{\leq n_0-1}=\Span\{e_1,\dots, e_{n_0-1}\}$, $P_{\geq n_0+2}$ the one onto the subspace $L_{\geq n_0+2}=\overline{\Span\{e_m:m\geq n_0+2\}}$ and $P_{n_0,\, n_0+1}$ the one onto $\Ker(D_\Lambda-\lambda_{m_0}I)=\Span\{e_{n_0},e_{n_0+1}\}$. Abusing notation let us denote by
$P_{n_0,n_0+1}^\perp$ the projection onto  $\left (\Span\{e_{n_0},e_{n_0+1}\}\right)^\perp$. Clearly
$$I-P_{n_0,n_0+1}=P_{n_0,n_0+1}^\perp= (P_{\leq n_0-1}+P_{\geq n_0+2}),$$
and since $M$ is reducing for $T_{\Lambda}$, and hence invariant under $S+S^{*}$, it holds that
$$(P_{n_0,n_0+1}^\perp (S+S^{*}))^n w_1\in M$$
for every $n\geq 0$.

\smallskip

Roughly speaking, the operator $(S+S^{*})$ is consecutively applied to a vector
$$u\in M\cap\, \, \overline{\Span\{e_m:m\neq n_0,n_0+1\}}$$
and then the projection ``eliminates'' the coordinates in $e_{n_0}$ and $e_{n_0+1}$ of the vector $(S+S^{*})u$ in order to obtain a new vector in $M\cap\, \, \overline{\Span\{e_m:m\neq n_0,n_0+1\}}$.

\smallskip

Now, since
$$A_{n_0-1}:=P_{\leq n_0-1}(S+S^{*})P_{\leq n_0-1}$$ is a linear operator acting on a finite-dimensional space, there exists a non-constant complex polynomial of degree $N$ $$q(z)=\sum_{\ell=0}^N a_\ell z^\ell$$
with $a_N=1$ such that $q(A_{n_0-1})=0$. Then the vector
$$w_2=q \left (P_{n_0,n_0+1}^\perp (S+S^{*})\right) w_1$$
belongs to $M\cap \, \, \overline{\Span\{e_m:m\geq n_0+2\}}$ and verifies $\langle w_2,e_{n_0+2+N}\rangle = 1$.

\smallskip

Let us consider
$$n_1=\min\{s\geq 1:\langle w_2,e_{n_0+1+s}\rangle\neq 0\}.$$ Then, the vector
$$w_3=(S+S^{*})^{n_1} w_2\in M$$ and satisfies
$$\langle w_3,e_{n_0} \rangle = 0 \quad \text{ and } \quad \langle w_3,e_{n_0+1}\rangle \neq 0,$$
which implies that $e_{n_0+1}\in M$. By Lemma \ref{densidadorbita}, it follows that $M=\ell^2$, a contradiction.

\medskip

\medskip

\noindent \textbf{\underline{Case (b)}}: \emph{Non-consecutive indexes.}

\medskip

\medskip

In this case, we consider three orthogonal projections:
\begin{itemize}
\item $P_{\leq n_0-1}$ onto $L_{\leq n_0-1}=\Span\{e_1,\dots,e_{n_0-1}\}$ (in the case $n_0\geq 2$),
\item $P_{[n_0+1, n_0+\ell_0-1]}$ onto $L_{[n_0+1, n_0+\ell_0-1]}=\Span\{e_{n_0+1},\dots,e_{n_0+\ell_0-1}\}$, and
\item $P_{\geq n_0+\ell_0+1}$ onto $L_{\geq n_0+\ell_0+1}=\overline{\Span\{e_m:m\geq n_0+\ell_0+1\}}$.
\end{itemize}

\smallskip

Likewise, we would consider two compressions of $S+S^{*}$ to finite-dimensional subspaces:
\begin{itemize}
\item $A_{n_0-1}=P_{\leq n_0-1}(S+S^{*})P_{\leq n_0-1}$,
\item $A_{[n_0+1, n_0+\ell_0-1]}=P_{[n_0+1, n_0+\ell_0-1]}(S+S^{*})P_{[n_0+1, n_0+\ell_0-1]}$,
\end{itemize}
and a non-constant complex polynomial $q(z)=\sum_{\ell=0}^N a_\ell z^\ell$ with unit leading term vanishing on the finite-dimensional operator:

 $$\begin{pmatrix}
 A_{n_0-1} & 0 \\
 0 & A_{[n_0+1, n_0+\ell_0-1]}
 \end{pmatrix}$$
 expressed with respect to the decomposition $L_{\leq n_0-1}\oplus L_{[n_0+1, n_0+\ell_0-1]}$.

\medskip

After taking a vector $v:=\alpha_1 e_{n_0}+ e_{n_0+\ell_0}$ in $M$,  we define
$$w_1=P_{n_0, n_0+\ell_0}^\perp (S+S^{*})v=\alpha_1 e_{n_0-1}+\alpha_1 e_{n_0+1}+ e_{n_0+\ell_0-1}+ e_{n_0+\ell_0+1}$$
also belonging to $M$.
Then
$$w_2=q\left (P_{n_0, n_0+\ell_0}^\perp(S+S^{*})\right) w_1$$
is a vector in $M\cap\overline{\Span\{e_m:m\geq n_0+\ell_0+1\}}$ with $\langle w_2,e_{n_0+\ell_0+N+1}\rangle=1\neq 0$.

\medskip

Taking $n_1=\min\{s\geq 1:\langle w_2,e_{n_0+\ell_0+s}\rangle\neq 0\}$ we have
$$w_3=(S+S^{*})^{n_1}w_2$$ is a non-zero vector in $M$ such that
$$\langle w_3 , e_{n_0}\rangle=0 \quad  \text{ and } \quad \langle w_3,e_{n_0+\ell_0}\rangle\neq 0,$$
implying $e_{n_0+\ell_0}\in M$ and, once again, Lemma \ref{densidadorbita} implies $M=\ell^2$ which contradicts the non-triviality of $M$.

\medskip

\medskip

Once the idea of the proof has been shown, our aim now is proving the general statement of Theorem \ref{irreduciblediagonaldimensionfinita}.
Assume $\Ker(D_\Lambda -\lambda_{m_0}I)$ is finite dimensional and write
$$\Ker(D_\Lambda -\lambda_{m_0}I)=\Span\left\{\cup_{j=0}^r\{e_{m_j},\dots,e_{m_j+s_j}\}\right\}$$
for some $r, s_0,\dots,s_r\in\mathbb{N}\cup \{0\}$ and $m_0\dots,m_r\in\mathbb{N}$ with $m_{j+1} > m_j+s_j+1$ for $0\leq j\leq r-1$ (when $r\geq 1$).

\medskip

Let us suppose that $M$ is a reducing subspace for $T_\Lambda$. The goal, as before, is proving that $M$ is  trivial.

\smallskip

For such a purpose, let us denote by $P_{\geq m_r+s_r+1}$ the orthogonal projection of $\ell^2$ onto
$$L_{\geq m_r+s_r+1}=\overline{\Span\{e_n: n\geq m_r+s_r+1\}}$$
and by $P_{\leq m_0-1}$ the orthogonal projection of $\ell^2$ onto
$$L_{\leq  m_0-1}=\Span\{e_1,\dots,e_{m_0-1}\}$$
when $m_0\geq 2$. Likewise, if $r\geq 1$ and $0\leq j\leq r-1$,  let $P_{[m_j+s_j+1,m_{j+1}-1]}$  denote the orthogonal projection of $\ell^2$ onto  the finite-dimensional subspace
$$L_{[m_j+s_j+1,m_{j+1}-1]}=\Span\{e_{m_j+s_j+1},\dots, e_{m_{j+1}-1}\}.$$
Then, let us consider
$$P^\perp_{\Ker(D_\Lambda -\lambda_{m_0}I)}=P_{\leq m_0-1}+\sum_{j=0}^{r-1}P_{[m_j+s_j+1,m_{j+1}-1]} + P_{\geq m_r+s_r+1},$$
where those summands not making sense (because of the values of either $m_0$ or $r$) are meant to be zero.

\smallskip

Now, let us consider the compression of $S+S^{*}$ to the subspaces $L_{\leq  m_0-1}, L_{[m_j+s_j+1,m_{j+1}-1]}$ and $L_{\geq m_r+s_r+1}$, respectively:
\begin{itemize}
\item $A_{\leq m_0-1}=P_{\leq m_0-1}(S+S^{*})P_{\leq m_0-1}$  if $m_0\geq 2$,
\item $A_{[m_{j}+s_{j}+1,m_{j+1}-1]}=P_{[m_j+s_j+1,m_{j+1}-1]}(S+S^{*})P_{[m_j+s_j+1,m_{j+1}-1]}$ for $j=0,\dots,r-1$ if $r\geq 1$,
\item $A_{\geq m_r+s_r+1}=P_{\geq m_r+s_r+1}(S+S^{*})P_{\geq m_r+s_r+1}$.
\end{itemize}

For the sake of simplicity, let us denote by $A_j$  the compressions of $(S+S^{*})$ to $L_{[m_j+s_j+1,m_{j+1}-1]}$ for $0\leq j \leq r-1$ in the case $r\geq 1$.

\smallskip

As we remarked in the previous cases, the compression $$V:=P^\perp_{\Ker(D_\Lambda -\lambda_{m_0}I)}(S+S^{*})P^\perp_{\Ker(D_\Lambda -\lambda_{m_0}I)}$$
leaves $M$ invariant. Observe that this operator has the following block-diagonal form

$$V=\begin{pmatrix}
\vspace{1mm} A_{\leq m_0-1} &  &  & & &   \\

 & \hspace{-4mm} A_0 & & & & \\
 \vspace{0.5mm}
 & & A_1 & & & \\
 \vspace{0.5mm}
 & & & \ddots & &\\
 \vspace{0.5mm}
 & & & & A_{r-1} &\\
 \vspace{-1mm}
 & & & & & \hspace{-3mm}A_{\geq m_r+s_r+1}
\end{pmatrix}$$

expressed with respect to the decomposition
$$\Ker(D_\Lambda-\lambda_{m_0}I)^\perp=L_{\leq m_0-1}\oplus L_{[m_0+s_0+1,m_1-1]}\oplus\dots \oplus L_{[m_{r-1}+s_{r-1}+1,m_r-1]}\oplus L_{\geq m_r+s_r+1},$$
whenever it makes sense, namely the nonsense summands (because of the values of $m_0$ or $r$) do not appear.

\smallskip

Once we have presented the different operators and the subspaces involved in the general setting, we distinguish two cases depending on the value of $r$.

\medskip

\noindent \textbf{\underline{Case 1}:} $r=0$. In this case the operator $V$ has the form
$$V=\begin{pmatrix}
A_{\leq m_0-1} &  \\
 &  A_{\geq m_0+s_0+1}
\end{pmatrix}$$
expressed with respect to the decomposition
$$\Ker(D_\Lambda-\lambda_{m_0}I)^\perp=L_{\leq m_0-1}\oplus  L_{\geq m_0+s_0+1},$$

\smallskip

Upon applying Lemma \ref{densidadorbita}, there must exist $v_{m_0}\in M$ such that
$$v_{m_0}=\sum_{j=m_0}^{m_0+s_0} \alpha_j e_j$$
where
$$\alpha_{m_0+s_0}=\langle v_{m_0},e_{m_0+s_0}\rangle =1.$$

\smallskip

\noindent If $m_0=1$, it follows that
$$(S+S^{*})v_{m_0}= u_1 + e_{m_0+s_0+1}$$
for some $u_1\in\Ker(D_\Lambda -\lambda_{m_0}I)$. Since
$$e_{m_0+s_0+1}=P^\perp_{\Ker(D_\Lambda -\lambda_{m_0}I)}(S+S^{*})v_{m_0}\in M $$
we have $e_{m_0+s_0+1}\in M$ and Lemma \ref{densidadorbita} implies $M=\ell^2$.

\smallskip

\noindent If $m_0\geq 2$, then
$$(S+S^{*})v_{m_0}= u_{m_0}+ e_{m_0+s_0+1} + \alpha_{m_0}e_{m_0-1}$$
for some $u_{m_0}\in\Ker(D_\Lambda -\lambda_{m_0}I)$. Then
$$ w_1 :=P^\perp_{\Ker(D_\Lambda -\lambda_{m_0}I)}(S+S^{*})v_{m_0}=\alpha_{m_0}e_{m_0-1} + e_{m_0+s_0+1}\in M.$$

\smallskip

Accordingly, $A_{\leq m_0-1}$ is a linear operator acting on a finite-dimensional space, so there exists a non-constant complex polynomial of degree $N$
$$q(z)=\sum_{\ell=0}^N a_\ell z^\ell$$
with $a_N=1$ such that $q(A_{\leq m_0-1})=0$. Then the vector
$$w_2=q(V)w_1$$
belongs to $M\cap\overline{\Span\{e_m:m\geq m_0+s_0+1\}}$ and verifies 
$$\langle w_2,e_{m_0+s_0+1+N}\rangle=1.$$ 

We consider the vector
$$w_3=(S+S^{*})^{n_1}w_2\in M$$
with $n_1=\min\{s\geq 1:\langle w_2,e_{m_0+s_0+s}\rangle\neq 0\}$. This vector verifies
$$\langle w_3,e_{m_0+i}\rangle=0 \quad 0\leq i\leq s_0-1 \!\!\quad \text{if } s_0\geq 1$$
and
$$\langle w_3,e_{m_0+s_0}\rangle\neq 0$$
which implies that $e_{m_0+s_0}\in M$. By Lemma \ref{densidadorbita}, it follows that $M=\ell^2$.

\smallskip

\smallskip

\smallskip

\noindent \textbf{\underline{Case 2}: $r\geq 1$.}  Lemma \ref{densidadorbita} implies that there must exist $v_{m_r}\in M$ such that
$$v_{m_r}=\sum_{j=0}^{r-1} u_j + \sum_{i=m_r}^{m_r+s_r}\alpha_i e_i$$
where $u_j\in\Span\{e_{m_j},\dots,e_{m_j+s_j}\}$ for $0\leq j\leq r-1$ and
$$\alpha_{m_r+s_r}=\langle v_{m_r},e_{m_r+s_r}\rangle =1.$$

\smallskip

We take the vector
$$w_1=P^\perp_{\Ker(D_\Lambda -\lambda_{m_0}I)}(S+S^{*}) v_{m_r}$$
which can be written in the following way
$$w_1=u_{\leq m_0-1}^{(1)}+\sum_{j=0}^{r-1}u_j^{(1)}+e_{m_r+s_r+1}$$
where $u_{\leq m_0-1}^{(1)}\in L_{\leq m_0-1}$ if $m_0\geq 2$, and $u_j^{(1)}\in L_{[m_j+s_j+1,m_{j+1}-1]}$ for $0\leq j\leq r-1$.

\smallskip

Since the operator
$$V_1:=\begin{pmatrix}
\vspace{1mm} A_{\leq m_0-1} &  &   & &   \\
 & \hspace{-4mm} A_0 &  & & \\
 \vspace{0.5mm}
 & &  A_1 & &  \\
 \vspace{0.5mm}
 & &  & \ddots  &\\
 \vspace{0.5mm}
 & & &  & A_{r-1}
\end{pmatrix}$$
acts on a finite-dimensional space, there exists a non-constant complex polynomial
$$q(z)=\sum_{\ell=0}^N a_\ell z^\ell$$
with $a_N=1$ such that $q(V_1)=0$.

\smallskip

Then the vector $w_2=q(V)w_1$ belongs to $M\cap\overline{\Span\{e_m:m\geq m_r+s_r+1\}}$ and verifies
$$\langle w_2,e_{m_r+s_r+1+N}\rangle=1.$$

\smallskip

Hence, defining $n_1$ and $w_3$ the same way as we did in the previous cases, we obtain $e_{m_r+s_r}\in M$ and Lemma \ref{densidadorbita} implies $M=\ell^2$.
\end{demode}

\medskip

\section{Invariant subspaces for operators with non-negative imaginary part}\label{section 4}

In this section we focus on studying the existence of non-trivial closed invariant subspaces for operators $T$ with non-negative imaginary part (not necessarily compact).

\smallskip

The next theorem suffices for the existence of non-trivial closed hyperinvariant subspaces for such operators and extends Foia\c{s}, Hamid, Onica and Pearcy's Theorem to a broader setting.

\begin{theorem}\label{theoautoadjunto}
Let $T\in\mathcal{B}(\mathcal{H})$ be a non-scalar operator with $\Impart T \geq 0$  and assume that there exists a self-adjoint operator $Q\in\mathcal{S}_T$.
If $Q$ has an eigenvalue $\lambda\in\mathbb{R}$ with $\lambda\neq 0,1$, then $T$ has non-trivial closed hyperinvariant subspaces.
\end{theorem}

\smallskip

Observe that if $\Impart T $ is both non-negative and compact, Proposition \ref{prop 2} yields the existence of a self-adjoint operator $Q\in\mathcal{S}_T$, and hence Theorem \ref{theoautoadjunto} comprises \cite[Theorem 1.6]{foias}.

\smallskip

\begin{proof}
Without loss of generality, we may suppose that both $\Rpart T$ and $\Impart T$ are non-zero  since otherwise $T$ would be a normal operator and hence, trivially, $T$ would have non-trivial closed hyperinvariant subspaces since it is not a multiple of the identity.

\medskip

Let $\lambda\in\sigma_p(Q)$ with $\lambda\neq 0,1$ and let $e\in\mathcal{H}\setminus \{0\}$ be an eigenvector for $Q$ associated to $\lambda$. Then
\begin{equation}\label{equation autovector}
        0=\langle (Q\Rpart T-\Rpart TQ)e,e\rangle = i \langle (\Impart TQ+Q\Impart T-2Q\Impart TQ) e,e\rangle = 2i \lambda (1-\lambda)\langle \Impart Te,e\rangle
\end{equation}
and, since $\Impart T\geq 0$, it follows that $\Impart T e=0$. Namely, $e\in \Ker(\Impart T)$.

\medskip

Likewise, Lemma \ref{lema 1} equation (\ref{eq1ext}) for $e$ yields
$$Q\Rpart T e-\lambda \Rpart T e= i (\lambda \Impart T e + Q\Impart T e)-2i\lambda Q\Impart Te=0, $$
so
$$Q \,\Rpart T e=\lambda \Rpart T e,$$
and hence, $\Ker(Q-\lambda I)$ is invariant under $\Rpart T$.

Accordingly, the non-trivial subspace $M=\Ker(Q-\lambda I)$ is a reducing subspace for $T$ contained in $\Ker \Impart T$. Since $\Impart T$ is assumed to be non-zero, by considering the restriction $\left. T\right|_M$, either $\left. T\right|_M$ is a multiple of the identity and hence $T$ clearly has a non-trivial hyperinvariant subspace because it has an eigenvector or $\left. T\right|_M$ is not a multiple of the identity, in which case  $\left. T\right|_M$ has a non-trivial closed hyperinvariant subspace. Thus, \cite[Theorem 1.4]{douglaspearcy} yields that so does $T$, which proves Theorem \ref{theoautoadjunto}.

\end{proof}

\begin{cor} \label{cor ab}
Let $T\in\mathcal{B}(\mathcal{H})$ be an operator with $\Impart T\geq 0$  and assume that there exists a self-adjoint operator $Q$ such that $(\beta I-Q) T(Q-\alpha I)$ is self-adjoint for some $\alpha,\beta\in\mathbb{R}$ with $\alpha\neq\beta$. If $Q$ has an eigenvalue $\lambda\in\mathbb{R}$ with $\lambda\neq \alpha,\beta$, then $T$ has a non-trivial closed hyperinvariant subspace whenever $T$ is not a multiple of the identity.
\end{cor}

The next result states that if the subclass $\mathcal{S}_T$ contains a normal operator $Q$, not being the zero or the identity operator, its point spectrum may determine the existence of hyperinvariant subspaces for $T$:

\begin{theorem}\label{theonormal}
Let $T\in\mathcal{B}(\mathcal{H})$ be an operator with $\Impart T\geq 0$ and assume that there exists a normal operator $Q\in\mathcal{S}_T$ different from $0$ and $I$. If $Q$ has an eigenvalue $\lambda\in\mathbb{R}$ with $\lambda\neq 0,1,\frac{1}{2}$, then $T$ has a non-trivial closed hyperinvariant subspace whenever it is not a multiple of the identity.
\end{theorem}


\begin{proof}
Let $e$ be an eigenvector of $Q$ associated with $\lambda$. Then, similarly to Theorem \ref{theoautoadjunto}, we obtain $\Impart Te=0$.

Particularizing \eqref{eq1ext} for $e$ and recalling $Qe=Q^{*}e=\lambda e$, we have
\begin{equation}\label{eqQnormal}
        (Q^{*}+\lambda (Q-Q^{*}))\Rpart Te=\lambda \Rpart Te.
\end{equation}

Using the operator $Q^{*}+\lambda(Q-Q^{*})$ is normal we obtain
    \begin{equation}\label{eq3}
        (Q+\lambda(Q^{*}-Q))\Rpart T e=\lambda \Rpart T e
    \end{equation}

The following two identities arise from combining \eqref{eqQnormal} and equation \eqref{eq3}
    $$(Q+Q^{*})\Rpart Te=2\lambda \Rpart Te,$$
    $$(1-2\lambda)(Q-Q^{*})\Rpart Te=0,$$
    so we get $Q\Rpart Te=Q^{*}\Rpart Te=\lambda \Rpart T e$. The first part implies $\Impart T\Rpart Te=0$ and proceeding as in Theorem \ref{theoautoadjunto} it is possible to show that $T$ has a non-trivial hyperinvariant subspace.
\end{proof}

Analogously to Corollary \ref{cor ab}, we have the following

\begin{cor}
Let $T\in\mathcal{B}(\mathcal{H})$ be an operator with $\Impart T\geq 0$ and assume there exists a normal operator $Q$ such that $(\beta I-Q)T(Q-\alpha I)$ is self-adjoint for some $\alpha,\beta\in\mathbb{R}$ with $\alpha\neq\beta$.
If $Q$ has an eigenvalue $\lambda\in\mathbb{R}$ with $\lambda\neq \alpha,\beta,\frac{\alpha+\beta}{2}$, then $T$ has a non-trivial closed hyperinvariant subspace whenever it is not a multiple of the identity.
\end{cor}

The next corollary deals with hyponormal (cohyponormal) $Q\in \mathcal{S}_T$, that is, $Q$ satisfies that the commutator $[Q^*,Q]\geq 0$ ($Q^*$ hyponormal). The proof is analogous to that of Theorem \ref{theonormal} and we omit it for brevity.

\begin{cor}\label{corhyponormal}
    Let $T\in\mathcal{B}(\mathcal{H})$ be an operator with $\Impart T\geq 0$  and assume there exists an operator $Q\in\mathcal{S}_T$.
    If $Q$ (respectively $Q^{*}$) is  hyponormal and has an eigenvalue $\lambda\in (1/2,\infty)\setminus \{1\}$ (respectively $\lambda\in (-\infty, 1/2)\setminus \{0\}$), then $T$ has a non-trivial hyperinvariant subspace if it is not a multiple of the identity.
\end{cor}

The assumption on the positiveness of $\Impart T$ in Theorem \ref{theonormal} plays an important role. Clearly, we can always assume, when looking for hyperinvariant subspaces, that the operator $T$ has positive imaginary part by taking $V:=T+i\|T\|$. However, the condition of $(I-Q)TQ$ being self-adjoint for $Q$ a normal operator does not necessarily imply $(I-Q)VQ$ is self-adjoint but only if
$$\sigma(Q)\subseteq \{z=a+ib\in\mathbb{C}:a^2-a=b^2\}.$$
However, the only possible real eigenvalues for such an operator $Q$ are $0$ and $1$.

\smallskip

Nevertheless, it is possible to prove the following result on the existence of invariant subspaces when the hypotheses $\Impart T\geq 0$ is dropped:

\begin{theorem}\label{theonormal2}
Let $T\in\mathcal{B}(\mathcal{H})$ be a linear bounded operator and assume that there exists a normal operator $Q\in\mathcal{S}_T$ different from $0$ and $I$.
If $Q$ has $\lambda=0$ or $\lambda=1$ as eigenvalue, then $T$ has non-trivial closed invariant subspaces.
\end{theorem}

\begin{proof}
Note that if $e$ is an eigenvector for $Q$ associated to $\lambda=0$ (resp, $\lambda=1$) then $Q^{*}T^{*}e=0$ (resp, $(I-Q)Te=0$). That is, if $\lambda=0$, (resp, $\lambda=1$), then the closure of the range of $Q$, $\overline{\ran(Q)}$ (resp, $\Ker(I-Q)$) is a non-trivial closed invariant subspace for $T$.
\end{proof}

The next theorem can be seen as a reciprocal of the theorem of Foia\c{s}, Hamid, Onica and Pearcy's in a broader scenario.

\begin{theorem}\label{garantíadeexistenciaQ}
Let $T\in\mathcal{B}(\mathcal{H})$ and let $\lambda\in\mathbb{R}$ with $\lambda\neq 0, 1$. If $T$ has a non-trivial reducing subspace $M\subseteq \Ker(\Impart T)$, then there exists a self-adjoint operator $Q\in\mathcal{S}_T$ such that $\lambda$ is an eigenvalue of $Q$.
\end{theorem}

Note that if $T$ has compact non-negative imaginary part, there exists a self-adjoint $Q\in \mathcal{S}_T$ by Proposition \ref{prop 2}, and by Foia\c{s}, Hamid, Onica and Pearcy's, if $\lambda$ is an eigenvalue of $Q$ in $(0,1)$, then $T$ has a non-trivial reducing subspace $M\subseteq \Ker(\Impart T)$. In this case, the reciprocal says that if such a reducing subspace exists, there exists a self-adjoint operator $Q$ having an eigenvalue in $(0,1)$.

\begin{proof}
Let $Q:=\lambda P_M$ where $P_M$ is the orthogonal projection onto $M$.
Then $TP_M=P_MT=T^{*}P_M$ and
$$(I-Q)TQ=TQ-QTQ=\lambda(1-\lambda)TP_M =\lambda(1-\lambda)T^{*}P_M=QT^{*}(I-Q),$$
from where the statement of Theorem \ref{garantíadeexistenciaQ} follows.
\end{proof}
	
Corollary \ref{corhyponormal} and Theorem \ref{garantíadeexistenciaQ} imply the following characterization.

\begin{cor} \label{characterisation}
$T\in \mathcal{B}(\mathcal{H})$ with $\Impart T\geq 0$ has a non-trivial reducing subspace $M$ with $M\subseteq \Ker(T-T^{*})$, if and only if there exists a hyponormal operator $Q\in\mathcal{S}_T$ with a real eigenvalue $\lambda\in(1/2,\infty)\setminus\{1\}$.
\end{cor}

\smallskip

We close this section by wondering how restrictive is the existence of a reducing subspace $M\subseteq \Ker (\Impart T)$ for an operator with compact imaginary part.
It is clear that such a subspace is not going to exist whenever $\Impart T$ is injective. However, there are even examples of operators where $\Impart T$ is not injective and $T$ is reducible, but none of the reducing subspaces of $T$ is contained in $\Ker (\Impart T)$.

\begin{example} Let $\mathcal{E}=\{e_n\}_{n\in\mathbb{N}}$ denote the canonical basis of $\ell^2$, $S$ the unilateral shift of index one and let $D_\Lambda$ a self-adjoint compact diagonal operator with respect to $\mathcal{E}$ associated to a sequence $\Lambda=\{\lambda_n\}_{n\in\mathbb{N}}$. Consider the linear bounded operator
$$\tilde{T}_{\Lambda}=S^2+S^{*2}+iD_\Lambda.$$
It is clear the non-trivial subspaces
$$M_1=\overline{\Span\{e_{2n}:n\in\mathbb{N}\}} \text{ and } M_2=\overline{\Span\{e_{2n-1}:n\in\mathbb{N}\}}$$
are reducing for $\tilde{T}_{\Lambda}$.

We claim that if there exist $n_1,n_2\in\mathbb{N}$ such that both $\lambda_{2n_1}$ and $\lambda_{2n_2-1}$ are non-zero, then none of the non-trivial reducing subspaces for $\tilde{T}_{\Lambda}$ is contained in $\Ker D_\Lambda$. Indeed, let $L$ be a non-trivial reducing subspace for $\tilde{T}_{\Lambda}$ with $L\subseteq \Ker D_\Lambda$. Note that $e_{2n_1}\in L^\perp \text{ and } (S^2+S^{*2})^n e_{2n_1}\in L^\perp\cap M_1$
for every $n\geq 0$.


\smallskip

Now, since $\left.(S^2+S^{*2})\right|_{M_1}$ is unitarily equivalent to the operator $S+S^{*}$ on $\ell^2$, it holds that
$$\overline{\Span\{e_{2n}:n\in\mathbb{N}\}}\subseteq L^\perp.$$
Analogously, since $(S^2+S^{*2})^n e_{2n_2-1}\in L^\perp\cap M_2$ for every $n\geq 0$, it follows that
$$\overline{\Span\{e_{2n-1}:n\in\mathbb{N}\}} \subseteq L^\perp$$
and we obtain $L=\{0\}$. Therefore, the claim follows.

\smallskip

\smallskip

Note that this idea can be easily extended to show a similar result for  any operator in $\ell^2$ of the form $S^m+S^{*m}+iD_\Lambda$ for some $m\geq 2$. In such a case we shall require the existence of some $n_1,\dots,n_m\in\mathbb{N}$ such that $\lambda_{n_jm+j}\neq 0$ for $j=1,\dots,m$.
\end{example}

\section{When is $(I-Q)TQ$ self-adjoint?} \label{section 5}

In order to study the existence of non-trivial closed invariant subspaces for a linear and bounded operator $T\in\mathcal{B}(\mathcal{H})$, it is enough to show the existence of a non-trivial orthogonal projection $P\in\mathcal{B}(\mathcal{H})$ such that $(I-P)TP=0$. In particular, this last operator would trivially be self-adjoint. Moreover, it is easy to show that if a projection $P$ belongs to the class $\mathcal{S}_T$, then $(I-P)TP=0$ and $P$ determines an invariant subspace for $T$. That is, the existence of a non-trivial invariant subspace for $T$ is equivalent to the existence of a non-trivial projection in the class of operators $\mathcal{S}_T$.

\medskip

Indeed, it would be enough to show the existence of a self-adjoint operator $Q\in\mathcal{S}_T$ such that $(I-Q)TQ=0$, since this would imply that either $T$ or $Q(I-Q)$ is non-injective. In any case $T$ would have non-trivial closed invariant subspaces.

\medskip

Then, when dealing with the \emph{Invariant Subspace Problem} for an arbitrary operator $T$, we may focus on showing the existence of a non-trivial self-adjoint operator $Q$ such that $(I-Q)TQ=0$. Or, equivalently, the existence of a non-trivial self-adjoint operator $Q\in\mathcal{S}_T$  such that $\sigma((I-Q)TQ)=\{0\}$ (since the spectral radius of a self-adjoint operator equals its norm).

\medskip

With this observation in mind, in what follows we focus on studying the (point) spectrum of operators of the form $(I-Q)TQ$ whenever $\Impart T\geq 0$ and $Q\in\mathcal{S}_T$.
The extreme case is when $(I-Q)TQ=\lambda I$ for some $\lambda\in\mathbb{R}$, in which the following computation
\begin{eqnarray*}
\lambda (I-Q)=(I-Q)(I-Q)TQ&=&(I-Q)QT^{*}(I-Q)\\
&=&(I-Q)(TQ-2iQ \Impart T Q)(I-Q)\\
&=&\lambda (I-Q)-2iQ(I-Q) \Impart T Q(I-Q)
\end{eqnarray*}
yields that $(I-Q)Q \Impart T (I-Q)Q=0$. From here, if $\Impart T$ is non-zero,  it follows that $\lambda=0$ and $\Ker Q(I-Q)\neq \{0\}$, which implies the existence of invariant subspaces.

\smallskip

The next theorem extends this idea further.

\smallskip

\begin{theorem} \label{autovalor}
Let $T\in\mathcal{B}(\mathcal{H})$ be a non-zero operator with $\Impart T\geq 0$ and let $Q\in\mathcal{S}_T$ be a self-adjoint operator different from $I$ and $0$ such that $\sigma_p(Q)\cap\{0,1\}=\emptyset$. If $(I-Q)TQ$ has an eigenvalue, then $T$ has a non-trivial hyperinvariant subspace whenever it is not a multiple of the identity.
\end{theorem}

\begin{proof}
Let $(I-Q)TQx=\lambda x$ for a non-zero vector $x\in\mathcal{H}$ and $\lambda\in\mathbb{R}$. Then
$$(TQ-2iQ\Impart TQ)(I-Q)x=QT^{*}(I-Q)x=(I-Q)TQx=\lambda x,$$
so
$$(I-Q)TQ(I-Q)x-2i(I-Q)Q\Impart TQ(I-Q)x=\lambda(I-Q)x.$$
In particular
$$\langle (I-Q)TQ(I-Q)x-2i(I-Q)Q \Impart T Q(I-Q)x-\lambda(I-Q)x,x\rangle =0.$$

Since $(I-Q)TQ$ is self-adjoint we have
$$ \langle (I-Q)TQ(I-Q)x-\lambda(I-Q)x,x\rangle =0,$$
so we get
$$\langle (I-Q)Q\Impart TQ(I-Q)x,x\rangle=0.$$
The condition $\Impart T\geq 0$ implies $\Impart TQ(I-Q)x=0$ and, then,  $\Rpart TQ(I-Q)x=\lambda x$.

\smallskip

Moreover, given $x\in M=\Ker((I-Q)TQ-\lambda I)$ we observe that
$$(I-Q)TQQx=QT^{*}(I-Q)Qx=Q\Rpart T(I-Q)Qx=\lambda Qx.$$
Accordingly, $M$ is both invariant for $Q$ and for $(I-Q)TQ$. Let $P_M$ be the corresponding orthogonal projection onto $M$. Having in mind that $Q$ and $(I-Q)TQ$ are self-adjoint operators, $P_M$ commutes with both and this implies that
$$(I-Q)(TP_M-P_MT)Q=0.$$
Hence, necessarily $TP_M=P_MT$ must hold. Consequently, $M$ is a reducing subspace for $T$. Moreover, since $Q(I-Q)$ is injective, leaves $M$ invariant and $\left.\Impart T Q(I-Q)\right|_M=0$, it holds $\left.\Impart T\right|_M=0$, so $M$ is contained in $\Ker \Impart T$. Finally, if $M=\HH$ we have $\Impart T=0$, so $T$ has a non--trivial hyperinvariant subspace. In the case $M$ is non--trivial, the fact that $T$ has a non-trivial closed hyperinvariant subspace follows as in Theorem \ref{theoautoadjunto}. This concludes the proof of Theorem \ref{autovalor}.
\end{proof}

\medskip

\begin{theorem} \label{invertibleprojection}
Let $T\in\mathcal{B}(\mathcal{H})$ be a non-zero operator with $\Impart T>0$ invertible and let $Q\in\mathcal{S}_T$ be self-adjoint. Then $Q$ is a projection.
\end{theorem}

\begin{proof}
Since $(I-Q)TQ$ is self-adjoint it follows that for every $\lambda\in\sigma((I-Q)TQ)\setminus\sigma_p((I-Q)TQ)$ there exists a sequence of unit vectors $\{x_n\}_{n\in\mathbb{N}}\subseteq \mathcal{H}$ converging weakly to $0$ such that $(I-Q)TQ x_n-\lambda x_n$ converges to $0$ in norm.

Now, arguing as in the proof of Theorem \ref{autovalor}, it follows that  $\Impart T Q(I-Q)x_n$ converges to $0$ in norm. Since $\Impart T$ is invertible we have $Q(I-Q)x_n$ converges to $0$.

Note that
$$(I-Q)TQx_n=QT^{*}(I-Q)x_n=(TQ-2iQ\Impart TQ)(I-Q)x_n,$$
so $(I-Q)TQx_n$ converges to $0$ in norm.

Similarly, for every $\lambda\in\sigma_p((I-Q)TQ)$ we have $Q(I-Q)x=0$ and $(I-Q)TQx=0$.

Consequently, $\sigma((I-Q)TQ)=\{0\}$ and, since $(I-Q)TQ$ is self-adjoint, we get $(I-Q)TQ=0$. Thus, every non-zero $x\in\mathcal{H}$ is an eigenvector for $(I-Q)TQ$ associated to $\lambda=0$, implying $Q(I-Q)x=0$ for every $x\in\mathcal{H}$. In particular $Q$ is a projection.
\end{proof}

\smallskip

Theorem \ref{invertibleprojection}  allows us to present an equivalent statement for the \emph{Invariant Subspace Problem}:

\smallskip

\smallskip

\begin{cor}  \label{ISP equiv}
Given a separable infinite-dimensional complex Hilbert space $\mathcal{H}$, every linear and bounded operator $T\in\mathcal{B}(\mathcal{H})$ has a non-trivial invariant subspace if and only if for every $T\in\mathcal{B}(\mathcal{H})$ there exists a self-adjoint operator $Q\in\mathcal{S}_T$ different from $0$ and $I$.
\end{cor}

\smallskip

\smallskip

Note that the existence of a non-trivial invariant subspace for an operator $T\in\mathcal{B}(\mathcal{H})$ is equivalent to the existence of a non-trivial invariant subspace for the operator $R:=T+i\alpha I$ for every $\alpha\in\mathbb{R}$, so we can just take $\alpha>\|\Impart T\|$ to get $\Impart R>0$ and invertible.

\smallskip

\begin{rem}
The proofs of both Theorems \ref{autovalor} and \ref{invertibleprojection} imply that in the case $\Impart T\geq 0$ (or $\Impart T\leq 0$)  and $Q\in \mathcal{S}_T$
$$\Ker((I-Q)TQ-\lambda I) \subseteq \Ker \Impart TQ(I-Q)$$
for every $\lambda\in\mathbb{R}$. In addition, if $\Impart T$ is injective, then  $\Ker Q(I-Q)= \Ker(I-Q)TQ$  and the only possible eigenvalue for $(I-Q)TQ$ is $\lambda=0$.
Further, in this latter case, if $(I-Q)TQ$ is diagonalizable, then $\sigma((I-Q)TQ)=\{0\}$ and $Q(I-Q)x=0$ for any of its eigenvectors $x$. Hence, $(I-Q)TQ=0$ and $Q(I-Q)=0$, implying that $Q$ is a projection.

\smallskip

Note that, if $T$ is a compact operator, then the Aronszajn-Smith procedure shows the existence of a non-trivial positive contraction $Q$ such that $(I-Q)TQ=0$. In particular, $(I-Q)TQ$ is diagonalizable and the previous comment applies. Accordingly, if $\Impart T$ is non-negative and injective, $Q$ must be a projection. In such a case, we may conclude that the weak limit of any sequence of projections coming from the Aronszajn-Smith procedure applied to a compact operator with non-negative and injective imaginary part is always a limit in the strong operator topology. In fact, we have also shown that every $Q\in \mathcal{S}_T$ is a projection as well independently that it is obtained through the Aronszajn-Smith procedure (since the operator $(I-Q)TQ$ is diagonalizable as well).
\end{rem}

\smallskip

We close this section with a class of examples of operators $T$ such that for every  positive contraction $Q\in\mathcal{S}_T$, it holds that $\Ker Q(I-Q)\neq 0$.

\smallskip

\subsection{A class of examples} In order to exhibit the aforementioned examples of operators, let  $\mathcal{E}$ denote the canonical basis on $\ell^2$, $\Lambda$ a non-null bounded sequence of real numbers  and $D_\Lambda$ the diagonal operator with respect to $\mathcal{E}$ associated to $\Lambda$. Clearly $\sigma(D_\Lambda)\subseteq \mathbb{R}$.

\smallskip

Let $\{\mu_j\}_{j\in \mathbb{N}}$ be a non--null positive $\ell^1$--sequence and $\{u_j\}_{j\in\mathbb{N}}$ an orthonormal basis of $\ell^2$ (not necessarily the canonical one). Let us consider the operator
$$\hat{T}_{\Lambda}=D_\Lambda+i \sum_{j\in\mathbb{N}} \mu_j u_j\otimes u_j.$$
Clearly $\hat{T}_{\Lambda}$ is a linear bounded operator with $\Impart \hat{T}_{\Lambda}$  a non--negative trace-class operator.

\smallskip

We claim that if  $Q\in\mathcal{S}_{\hat{T}_{\Lambda}}$ is a positive contraction, then  $Q(I-Q)u_j=0$ for every $j\in\mathbb{N}$ such that $\mu_j\neq 0$.

\smallskip

Note that for each $n\in\mathbb{N}$
\begin{align*}
0&=\langle (Q\Rpart \hat{T}_{\Lambda}-\Rpart \hat{T}_{\Lambda} Q)e_n,e_n\rangle\\ &= i \langle  (Q\Impart \hat{T}_{\Lambda}+\Impart \hat{T}_{\Lambda} Q-2Q\Impart \hat{T}_{\Lambda} Q)e_n,e_n\rangle,
\end{align*}
so the trace--class operator $L_1:=Q\Impart \hat{T}_{\Lambda}+\Impart \hat{T}_{\Lambda} Q-2Q\Impart \hat{T}_{\Lambda} Q$ verifies 
$$\text{tr}(L_1) =\sum_n \langle L_1 e_n,e_n\rangle =0.$$

Now, using $\Impart \hat{T}_\Lambda$ is a trace-class operator, so $\text{tr}(\Impart \hat{T}_\Lambda R)=\text{tr}(R\Impart \hat{T}_\Lambda)$ for every $R\in\B(\HH)$  (see \cite[Lemma 2.1]{laurienordgren}) we have
\begin{align*}
    0&=\text{tr}(L_1)=\text{tr}(Q\Impart \hat{T}_{\Lambda})+\text{tr}(\Impart \hat{T}_{\Lambda} Q)-2\text{tr}(Q\Impart \hat{T}_{\Lambda} Q)\\
    &= \text{tr}(\Impart \hat{T}_{\Lambda}Q)+\text{tr}(\Impart \hat{T}_{\Lambda} Q) - 2\text{tr}(\Impart \hat{T}_{\Lambda}Q^2)\\
    &=2\text{tr}(\Impart \hat{T}_{\Lambda}Q(I-Q))
\end{align*}

\noindent Accordingly, since the trace does not depend on the orthonormal basis of $\HH$
$$0=2\sum_{j\in\mathbb{N}}\mu_j\langle (I-Q)Qu_j,u_j\rangle =2\sum_{j\in\mathbb{N}}\mu_j\langle Q(I-Q)u_j,u_j\rangle,$$
which implies $Q(I-Q)u_j=0$ for every $j\in\mathbb{N}$ such that $\mu_j\neq 0$ as claimed.

\smallskip

Since $\{\mu_j\}_{j\in \mathbb{N}}$ is a non--null sequence, this implies that $\Ker Q(I-Q)\neq 0$. Moreover, we have shown $Q(I-Q)\Impart T=0$, so taking adjoints we have $\Impart T Q(I-Q)=0$. Hence, if $\Impart T$ is injective, then $Q$ is an orthogonal projection.

\smallskip

Since $\{\mu_j\}_{j\in \mathbb{N}}$ is a non-null sequence, this implies that $\Ker Q(I-Q)\neq 0$ and, in addition, $Q$ is a projection whenever $\Impart \hat{T}_{\Lambda}$ is injective.

\begin{rem}
As a particular instance, when $\Impart \hat{T}_{\Lambda}=u\otimes u$ is a rank-one operator, every positive contraction $Q\in\mathcal{S}_{\hat{T}_{\Lambda}}$ verifies $Q(I-Q)u=0$.
\end{rem}

\section{Extension for operators with arbitrary imaginary part} \label{section 6}

In this section, our aim is studying operators with arbitrary imaginary part. In particular, we will provide a proof of a theorem of Lomonosov \cite{Lomonosov2}, which establishes that every linear bounded operator with non-zero compact imaginary part has non-trivial \emph{real invariant subspaces}.

\smallskip

\begin{prop}\label{autovalornecesariamenteultrareducing}
Let $T=\Rpart T+i\Impart T$ be a linear bounded operator and let $Q\in\mathcal{S}_T$ be a self-adjoint operator with a real eigenvalue $\lambda\neq 0 , 1$. The subspace $\Ker(Q-\lambda I)$ is reducing  for $T$ if and only if $\Ker(Q-\lambda I)$ is invariant for $T$ and $\Ker(Q-\lambda I)\subseteq \Ker(\Impart T)$.
\end{prop}

\begin{proof}
The sufficient condition is clear. Accordingly, let us show it is also necessary. Let us assume that $\Ker(Q-\lambda I)$ is a reducing subspace for $T$ and let $P$ be the projection onto $\Ker(Q-\lambda I)$. Then
$$(I-Q)TQP=\lambda(I-Q)TP=\lambda(I-Q)PT=\lambda(1-\lambda)PT=\lambda(1-\lambda)TP.$$

On the other side
$$QT^{*}(I-Q)P=(1-\lambda)QT^{*}P=(1-\lambda)QPT^{*}=(1-\lambda)\lambda PT^{*}=\lambda(1-\lambda)T^{*}P,$$
which yields that $TP=T^{*}P$ and the result follows.
\end{proof}

\smallskip

\begin{lemma}\label{propiedadextendida}
Let $T,R\in\mathcal{B}(\mathcal{H})$ and let $Q\in\mathcal{S}_T\cap\mathcal{S}_R$ be self-adjoint.
    Then $Q\in\mathcal{S}_{RT+TR}\cap\mathcal{S}_{\frac{1}{2i}(RT-TR)}$.
\end{lemma}

\begin{proof}
We have
$$TQ-QT^{*}=2iQ\Impart T Q,$$
$$RQ-QR^{*}=2iQ\Impart RQ.$$

Then
\begin{align*}
TRQ&=T(QR^{*}+2iQ\Impart R Q)=QT^{*}R^{*}+2iQ\Impart T QR^{*}+2iTQ \Impart R Q\\
&=QT^{*}R^{*}+2iQ\Impart T (RQ-2iQ\Impart R Q)+2i(QT^{*}\Impart R Q+2iQ \Impart T Q\Impart R Q)\\
&=QT^{*}R^{*}+2iQ\Impart T RQ+2iQT^{*}\Impart R Q\\
&=QT^{*}R^{*}+QTRQ-QT^{*}RQ+QT^{*}RQ-QT^{*}R^{*}Q\\
&=QT^{*}R^{*}+QTRQ-QT^{*}R^{*}Q.
\end{align*}

Thus
$$(I-Q)TRQ=TRQ-QTRQ=QT^{*}R^{*}-QT^{*}R^{*}Q=QT^{*}R^{*}(I-Q)$$
and, by symmetry, we also have
$$(I-Q)RTQ=QR^{*}T^{*}(I-Q).$$

Hence,
$$(I-Q)(RT+TR)Q=Q(R^{*}T^{*}+T^{*}R^{*})(I-Q)=Q(RT+TR)^{*}(I-Q)$$
$$(I-Q)\frac{1}{2i}(RT-TR)Q=Q\frac{1}{2i}(R^{*}T^{*}-T^{*}R^{*})(I-Q)=Q\left(\frac{1}{2i}(RT-TR)\right)^{*}(I-Q)$$
and the result follows.
\end{proof}

\begin{cor}\label{propiedadextendidaconmutantes}
Let $T,R\in\mathcal{B}(\mathcal{H})$ and let $Q\in\mathcal{S}_{T}\cap\mathcal{S}_R$ be self-adjoint. Then
\begin{enumerate}
\item[1.] If $RT=TR$, then $Q\in\mathcal{S}_{RT}$.
\item[2.] $Q\in\mathcal{S}_{T^n}$ for every $n\in\mathbb{N}$.
\item[3.] If $TR=-RT$ then $Q\in\mathcal{S}_{iRT}$.
\end{enumerate}
\end{cor}

\smallskip

The previous corollary can be used in order to give an alternative proof of a theorem of Lomonosov \cite[Theorem 1]{Lomonosov2}.
	
\begin{cor}
Let $T\in
\B(\mathcal{H})$ be an operator with compact imaginary part. Then $T$ has a nontrivial closed real invariant subspace.
\end{cor}

\begin{proof}
Since $T$ has compact imaginary part, there exists a self-adjoint operator $Q\in\mathcal{S}_T$ different from $0$ and $I$.
Moreover, it also holds $Q\in\mathcal{S}_{T^n}$ for every $n\in\mathbb{N}$ by Corollary \ref{propiedadextendidaconmutantes}.

\smallskip

Let $x\in\mathcal{H}$ such that $Qx\neq 0$ and $(I-Q)x\neq 0$. Then it holds
$$\langle T^n Qx, (I-Q)x\rangle =\langle (I-Q)T^nQx,x\rangle$$
is real for every $n\in\mathbb{N}$. Accordingly, the closed real subspace $M$ spanned by the vectors $\{T^n Qx\}_{n\geq 0}$ is invariant and does not contain the vector $i(I-Q)x$. From here, the result follows.
\end{proof}

\begin{prop}\label{reducingnecesariamente}
Let $T\in\mathcal{B}(\mathcal{H})$ and let $Q\in\mathcal{S}_T$ be self-adjoint with $\sigma_p(Q)\cap\{0,1\}=\emptyset$. If there exists a non-trivial subspace $M$ invariant for both $T$ and $Q$ then $M$ is a reducing subspace for $T$.
\end{prop}
\begin{proof}
Notice $M$ is invariant for the operator $(I-Q)TQ=QT^{*}(I-Q)$ since it is invariant for both $T$ and $Q$.

Assume $M$ is non-reducing for $T$, so there exists a non-zero vector $x_0\in M$ such that
$$T^{*}x_0=m_0+v_0$$
 with $m_0\in M$ and $v_0\in M^\perp\setminus\{0\}$. Since $M$ is invariant for the self-adjoint operator $I-Q$ and $\Ker (I-Q)=\{0\}$ there exists a sequence $\{z_n\}_{n\in\mathbb{N}}\subset M$ such that $(I-Q)z_n\longrightarrow x_0$ as $n\to\infty$.

 Then $Qv_0=QT^{*}x_0-Qm_0=\lim_n QT^{*}(I-Q)z_n-Qm_0\in M$. Since $Qv_0\in M^\perp$, it must hold $Qv_0=0$, which is a contradiction with the injectivity of $Q$.
\end{proof}


\begin{cor}
Let $T\in\mathcal{B}(\mathcal{H})$ an injective operator and $Q\in\mathcal{S}_T$ self-adjoint. If $\sigma_p(Q)\cap\{0,1\}=\emptyset$ but there exists some real $\lambda\in\sigma_p(Q)$ then $\Ker(Q-\lambda I)$ is invariant for $T$ if and only if $\Ker(Q-\lambda I)$ is reducing for $T$ with $\Ker(Q-\lambda I)\subseteq \Ker(\Impart T)$.
\end{cor}

\begin{proof}
Follows from Proposition  \ref{reducingnecesariamente} and Proposition \ref{autovalornecesariamenteultrareducing}.
\end{proof}

\begin{cor} \label{corconmutantededosoperadoresconlacondicion}
Let $T\in\mathcal{B}(\mathcal{H})$ and let $Q,S\in\mathcal{S}_T$ be two commuting self-adjoint operators different from $0$ and $I$ such that $0,1\notin\sigma_p(Q)\cup\sigma_p(S)$. If there exists a non-zero vector $x\in\mathcal{H}$ such that $Qx= Sx$, then either $T$ has a non-trivial reducing subspace or $Q=S$.
\end{cor}

\begin{proof}
Note that the commutativity of $S$ and $Q$ implies
$$(I-Q)STQ=QST^{*}(I-Q)$$
$$(I-S)QTS=SQT^{*}(I-S).$$
Hence,
$$STQ-QSTQ=QST^{*}-QST^{*}Q,$$
$$QTS-QSTS=QST^{*}-QST^{*}S.$$

Subtracting both expressions we deduce
$$STQ-QTS+QST(S-Q)=QST^{*}(S-Q)$$
and particularizing this expression at $x$ we get $(S-Q)TQx=0$.

Now, since $\Ker(Q-S)$ is invariant for $Q$ and $\Ker Q=\{0\}$ it holds $\overline{Q(\Ker(Q-S))}=\Ker(Q-S)$ and we have $T\Ker(Q-S)\subseteq \Ker(Q-S)$. Then Proposition \ref{reducingnecesariamente} implies $\Ker(Q-S)$ is a non-trivial reducing subspace for $T$ if $Q\neq S$.
\end{proof}

\begin{cor}
Let $T\in\mathcal{B}(\HH)$ and let $S\in\mathcal{S}_T$ be self-adjoint. If there exists a non-zero vector $u\in\mathcal{H}$ such that $Su=\lambda u$ and $ST^{*}u=\gamma u$ for some $\lambda,\gamma\in\mathbb{R}$ with $\lambda\neq 0,1$ then  $T$ has a non-trivial invariant subspace.
\end{cor}
\begin{proof}
Just take $Q:=S+u\otimes u$, so $Q$ is a self-adjoint operator such that $(I-Q)TQ$ is self-adjoint since $ST^{*}u=\gamma u$ and $\langle \Impart T u,u\rangle=0$. Moreover, $SQ=QS$ since $Su=\lambda u$. Since we can assume $0,1\notin\sigma_p(Q)\cup\sigma_p(S)$, just apply Corollary \ref{corconmutantededosoperadoresconlacondicion} to obtain the result.
\end{proof}

\subsection{Forcing $\Impart T$ to be non-negative} One way to avoid working with non-necessarily positive imaginary parts when looking for reducing subspaces of operators $T\in \mathcal{B}(\mathcal{H})$ is to consider $\tilde{T}=\Rpart T+i|\Impart T|$, where $|\Impart T|$ denotes the modulus of the operator $\Impart T$. It is clear that $|\Impart T|e=0$ if and only if $\Impart Te=0$ and  next result establishes that the reducing subspaces $M\subseteq \Ker\Impart T$ coincide with those $M\subseteq \Ker \Impart \tilde{T}$.

\begin{prop}
	Given a linear bounded operator $T=\Rpart T+i\Impart T$, the following statements are equivalent:
	\begin{enumerate}
	\item[(1)] $T$ has a non-trivial reducing subspace $M\subseteq \Ker\Impart T$,
	\item[(2)] $\tilde{T}$ has a non-trivial reducing subspace $M\subseteq \Ker|\Impart T|$,
	\item[(3)] There exists a self-adjoint operator $Q\in\mathcal{S}_{\tilde{T}}$ with real eigenvalue $\lambda\neq 0,1$.
	\item[(4)] There exists a hyponormal operator $Q\in\mathcal{S}_{\tilde{T}}$ with a real eigenvalue $\lambda\neq 0,1,\frac{1}{2}$.
	\end{enumerate}	
	\end{prop}

\begin{proof}
The equivalence between $(1)$ and $(2)$ comes from the fact $\Ker \Impart T=\Ker |\Impart T|$, the equivalence between $(2)$ and $(3)$ comes from Theorem \ref{theoautoadjunto} and Theorem \ref{garantíadeexistenciaQ} and the equivalence between $(2)$ and $(4)$ comes from Corollary \ref{corhyponormal} and Theorem \ref{garantíadeexistenciaQ}.
\end{proof}

In the context of the results in Section \ref{section 5}, note that  the only way for $(I-Q)TQ$ and $(I-Q)\tilde{T}Q$ being self-adjoint for a fixed self-adjoint operator $Q$ is that
$$(I-Q)(|\Impart T|-\Impart T)Q+Q(|\Impart T|-\Impart T)(I-Q)=0.$$
However, in general, the self-adjoint operator obtained in the Aronszajn-Smith procedure for $T$ is different from the one obtained for $\tilde{T}$.

\section{A final remark} \label{section 7}

As it was pointed out in Remark \ref{remark 3.10},  given a bounded non-null sequence of complex numbers $\Lambda$, the operators $T_{\Lambda}=S+S^{*} + iD_{\Lambda}$ exhibited in Section \ref{section 3} have a matrix representation with respect to $\mathcal{E}=\{e_n\}_{n\in \mathbb{N}}$ which is \emph{tridiagonal} and, in general, it is unknown whether every linear bounded operator with a tridiagonal matrix representation with respect to an orthonormal basis has non-trivial closed invariant subspaces.

\smallskip

Among those operators $T_{\Lambda}=S+S^{*}+iD_\Lambda$ shown to be irreducible (for instance when $\Lambda=\{\lambda_n\}$ is any sequence converging to zero), there are plenty of them having non-trivial closed invariant subspaces (for instance, when the sequence $\Lambda$ belongs to some of the spaces $\ell^p$ for $1\leq p<\infty$ or when the sequence $\{\lambda_n/(2n-1)\}_{n\in \mathbb{N}}$ belongs to $\ell^1$).

\smallskip

When studying the existence of non-trivial invariant subspaces for $T_{\Lambda}$ when $\Lambda$ is any bounded sequence, a first approach is studying the point spectra of the $T_{\Lambda}$'s. However, the existence of eigenvalues for such operators is not guaranteed even if the operators $D_\Lambda$'s are of finite rank as we will show in this section.

\smallskip

For such a purpose, given a non--zero complex bounded sequence $\Lambda = \{\lambda_n\}_{n\in\mathbb{N}}$ we consider the operator $C_\Lambda=S+S^{*}+D_\Lambda$ where $D_\Lambda$ is diagonal with respect to $\mathcal{E}$ with eigenvalues $\{\lambda_n\}_{n\in\N}$. Hence, given  $m\in\mathbb{N}$ and $\zeta\in\mathbb{C}$ we denote the determinant of the $m\times m$ matrix of the operator $P_{\leq m} (C_\Lambda -\zeta I) P_{\leq m}$ by
$$J_{\Lambda,m}(\zeta)=\det[P_{\leq m} (C_\Lambda -\zeta I) P_{\leq m}],$$
where $P_{\leq m}$ is the orthogonal projection of $\ell^2$ onto $\Span\{e_1,\dots,e_m\}$.

\smallskip

\begin{prop}\label{espectroperturbacionfinita}
Let $\mathcal{E}=\{e_n\}_{n\in\mathbb{N}}$ denote the canonical basis of $\ell^2$, $S$ the unilateral shift of index one and  $D_\Lambda$  a non-zero finite-rank diagonal operator with respect to $\mathcal{E}$ associated to a sequence $\Lambda=\{\lambda_n\}_{n\in\mathbb{N}}$. If $m\in\mathbb{N}$ verifies $\lambda_n=0$ for every $n\geq m+1$, then $\zeta\in\sigma_p(C_{\Lambda})$ if and only if
\begin{equation}\label{eq10}
r(\zeta)\big (\lambda_m J_{\Lambda,m-1}(\zeta)-J_{\Lambda,m-2}(\zeta) \big )=J_{\Lambda,m-1}(\zeta)
\end{equation}
with $J_{\Lambda,-1}(\zeta)\equiv 0$, $J_{\Lambda,0}\equiv 1$ and $$r(\zeta)\in\left\{r_+(\zeta)=\frac{\zeta+\sqrt{\zeta^2-4}}{2},r_{-}(\zeta)=\frac{\zeta-\sqrt{\zeta^2-4}}{2}\right\}\cap \mathbb{D},$$
where $\mathbb{D}$ denotes the open unit disk.
\end{prop}

\smallskip

The proof consists of an involved computation and we include it for the sake of completeness.

\smallskip

\begin{proof}
Let $x\in\ell^2$ be an eigenvector for $T_\Lambda$ associated to an eigenvalue $\zeta\in\mathbb{C}$, namely,
$$(S+S^{*})x=\zeta x - D_\Lambda x.$$

Since $(S^{*})^m D_\Lambda=0$ we obtain
$$(S^{*}-r_+(\zeta))(S^{*}-r_{-}(\zeta))(S^{*})^{m-1}x=((S^{*})^2 -\zeta S^{*}+I)(S^{*})^{m-1}x=0.$$

\smallskip

Now, since $|r_+(\zeta)||r_-(\zeta)|=1$, we distinguish two possibilities:

\medskip

\noindent \underline{\textbf{Case 1:}} $|r_+(\zeta)|=|r_-(\zeta)|=1$.

\medskip

This implies $(S^{*})^{m-1}x=0$ since $\sigma_p(S^{*})=\mathbb{D}$. Then $x=\sum_{j=1}^{m-1} \alpha_j e_j$ for some $\alpha_1,\dots,\alpha_{m-1}\in\mathbb{C}$. But the condition $C_\Lambda x =\zeta x$ clearly forces $x=0$, so $\zeta$ is not an eigenvalue for $C_\Lambda$.

\medskip

\medskip

\noindent \underline{\textbf{Case 2:}} $|r_+(\zeta)|<1<|r_-(\zeta)|$ (the case $|r_-(\zeta)|<1<|r_+(\zeta)|$ is completely analogous).

\medskip

Here we observe that
$$(S^{*}-r_+(\zeta))(S^{*})^{m-1}x=0,$$
so
$$(S^{*})^{m-1}x\in\Ker(S^{*}-r_+(\zeta)I).$$
Accordingly, $(S^{*})^{m-1}x= \gamma \sum_{j=1}^\infty r_+(\zeta)^j e_j$ for some $\gamma\in\mathbb{C}\setminus\{0\}$ ($\gamma=0$ would yield to a contradiction as in Case 1). Without loss of generality we may consider the case $\gamma=1$.

\smallskip

\smallskip

Now, we argue depending if $m=1$, $m=2$ or $m\geq 3$, respectively.

\smallskip

\begin{itemize}
\item If $m=1$ we get
$$C_\Lambda x = S x + r_+(\zeta) x + \lambda_1 r_+(\zeta) e_1 = r_+(\zeta) x + \frac{1}{r_+(\zeta)}x-e_1+\lambda_1 r_+(\zeta) e_1,$$
and the condition $C_\Lambda x = \zeta x$ is then equivalent to
$$-1+\lambda_1 r_+(\zeta) =0,$$
that is,
$$r_+(\zeta)(\lambda_1 J_{\Lambda,0}(\zeta)-J_{\Lambda,-1}(\zeta))=J_{\Lambda,0}(\zeta),$$
as claimed for $m=1$.

\smallskip

\item If $m=2$ we have $x=\alpha_1 e_1 + v_2$ with  $v_2=\sum_{j=1}^\infty r_+(\zeta)^j e_{j+1}$ and we deduce
$$C_\Lambda x = \alpha_1 e_2  +  \lambda_1 \alpha_1 e_1 +  \frac{1}{r_+(\zeta)}v_2-e_2 + r_+(\zeta) e_1 + r_+(\zeta)v_2 +  \lambda_2 r_+(\zeta) e_2,$$
so $C_\Lambda x = \zeta x$ if and only if
$$\alpha_1 e_2 +  \lambda_1  \alpha_1 e_1 - e_2 + r_+(\zeta) e_1+ \lambda_2 r_+(\zeta)e_2 = \zeta \alpha_1 e_1 .$$

\smallskip

That is
\begin{eqnarray*}
\alpha_1&=&1 -  \lambda_2 r_+(\zeta),\\
\lambda_1 \alpha_1 + r_+(\zeta)& = &\zeta \alpha_1,
\end{eqnarray*}
so
$$r_+(\zeta)=(\zeta-\lambda_1)\alpha_1,$$
and this is equivalent to
$$r_+(\zeta)(\lambda_2(\lambda_1-\zeta)-1)=\lambda_1-\zeta,$$
that is,
$$r_+(\zeta)(\lambda_2J_{\Lambda,1}(\zeta)-J_{\Lambda,0}(\zeta))=J_{\Lambda,1}(\zeta),$$
as stated for $m=2$.

\smallskip

\item If $m\geq 3$, we have $x= u_m+ v_m$ with $u_m=\sum_{j=1}^{m-1}\alpha_j e_j$ and $v_m=\sum_{j=1}^\infty r_+(\zeta)^j e_{j+m-1}$. Thus
$$C_\Lambda x = (S+S^{*})u_m + D_\Lambda u_m + \frac{1}{r_+(\zeta)}v_m - e_m + r_+(\zeta) e_{m-1}+r_+(\zeta)v_m +  \lambda_m r_+(\zeta) e_m,$$
and the condition $C_\Lambda x=\zeta x$ can be written in the form
$$A\alpha=b,$$ where
$$A=\begin{pmatrix}
P_{\leq m-1}(C_\Lambda-\zeta)P_{\leq m-1}\\
z
\end{pmatrix},  \quad \alpha = \begin{pmatrix}
\alpha_1 \\
\vdots \\
\alpha_{m-1}
\end{pmatrix}, \text{ and} \quad b= \begin{pmatrix}
0 \\
\vdots \\
0\\
-r_+(\zeta) \\
1-\lambda_m r_+(\zeta)
\end{pmatrix}$$
with $z=(0\cdots 0 \, \, 1)
\in M_{1\times (m-1)}(\mathbb{C})$.  Since this is a linear system of $m$ equations on $m-1$ variables (the coefficients $\alpha_1,\dots ,\alpha_{m-1}$ of $u_m$), having solution is equivalent to the fact that the extended matrix $[A|b]$ is non-invertible. Now,
$$\det([A|b])=(1-\lambda_m r_+(\zeta))J_{\Lambda,{m-1}}(\zeta)+r_+(\zeta)J_{\Lambda,m-2}(\zeta)$$
so the statement of Proposition \ref{espectroperturbacionfinita} is proved.
\end{itemize}
\end{proof}

\smallskip

Although for high values of $m$ the equation \eqref{eq10} turns out to be difficult to solve, the case $m=1$ is straightforward (i.e. in the case $D_\Lambda=\lambda_1 e_1\otimes e_1$ for some $\lambda_1\in\mathbb{C}$ and $C_\Lambda$ is a rank-one perturbation of $S+S^{*}$). We include the corresponding computation in the following corollary.

\smallskip

\begin{cor}
Let $\mathcal{E}=\{e_n\}_{n\in\mathbb{N}}$ denote the canonical basis of $\ell^2$, $S$ the unilateral shift of index one and let $\lambda_1\in\mathbb{C}$.
 The point spectrum of the operator $C_{\lambda_1}=S+S^{*}+\lambda_1 e_1\otimes e_1$ is
 $$\sigma_p(C_{\lambda_1})=\left\{\begin{array}{lcc} \lambda_1 + \frac{1}{\lambda_1} & \text{ if } & |\lambda_1|>1\\
 \emptyset & \text{ if } & |\lambda_1|\leq 1 \end{array}\right.$$
\end{cor}

\begin{proof}
Equation \eqref{eq10} for the case $m=1$ turns out to be
$$\lambda_1r(\zeta)=1,$$
where
$$r(\zeta)\in\left\{r_+(\zeta)=\frac{\zeta+\sqrt{\zeta^2-4}}{2},r_{-}(\zeta)=\frac{\zeta-\sqrt{\zeta^2-4}}{2}\right\}\cap \mathbb{D}.$$

\smallskip

Accordingly, if $|\lambda_1|\leq 1$
$$\sigma_p(C_{\lambda_1})=\emptyset.$$
If $|\lambda_1|>1$, we claim that if $\zeta\in\mathbb{C}$ satisfies the equation above then
$$\zeta=\lambda_1+\frac{1}{\lambda_1}.$$
Indeed, if $r(\zeta)=\frac{1}{\lambda_1}$, then
$$\zeta^2-4=\left(2\frac{1}{\lambda_1}-\zeta\right)^2=4\left(\frac{1}{\lambda_1^2}-\frac{\zeta}{\lambda_1}\right)+\zeta^2$$
which yields the claim.

\smallskip

Now, note that for $\zeta=\lambda_1+\frac{1}{\lambda_1}$ the computation
$$\frac{\zeta-\sqrt{\zeta^2-4}}{2}=\frac{\zeta-\sqrt{\left(\lambda_1-\frac{1}{\lambda_1}\right)^2}}{2}=\frac{1}{\lambda_1}$$
shows that \eqref{eq10} is satisfied, so it is an eigenvalue of $C_{\lambda_1}$, as we wished to show.
\end{proof}

\section*{Acknowledgements}

This work is part of the first author's doctoral thesis that is being pursued under the supervision of the second author.

\section*{Declaration of AI Assistance}

The authors did not use any AI tool for either the inspiration or the proofs of the results included in this manuscript.

	\end{document}